\documentclass[parskip=half]{scrartcl}
\usepackage[utf8]{inputenc}
\usepackage[T1]{fontenc}
\usepackage{lmodern}
\usepackage{amsmath,amssymb,amsthm,amsfonts,dsfont,bm,mathtools,colonequals}
\usepackage{enumerate,color}
\usepackage[dvipsnames]{xcolor}
\usepackage{hyperref}
\hypersetup{
  colorlinks=true,
  linkcolor=blue!50!black,
  citecolor=red!50!black,
  urlcolor=RoyalBlue,
  pdftitle={Blow-up in the fully parabolic Keller--Segel system with logistic source},
  pdfauthor={Fuest, Lankeit, Mizukami},
  pdfkeywords={},
  bookmarksopen=true,
}
\newcommand{\tops}{\texorpdfstring}

\usepackage[numbers]{natbib}

\makeatletter
\renewenvironment{proof}[1][\proofname]{\par
  \pushQED{\qed}%
  \normalfont \topsep0\p@\relax
  \trivlist
  \item[\hskip\labelsep\scshape
  #1\@addpunct{.}]\ignorespaces
}{%
  \popQED\endtrivlist\@endpefalse
}
\makeatother

\numberwithin{equation}{section} 
\newtheorem{thm}{Theorem}[section]
\newtheorem{corollary}[thm]{Corollary}
\newtheorem{lem}[thm]{Lemma}

\theoremstyle{definition}
\newtheorem{df}[thm]{Definition}
\newtheorem{remark}[thm]{Remark}
\newtheorem{notation}[thm]{Notation}
\newtheorem*{prth1.1}{Proof of Theorem 1.1}
\newtheorem*{lem*}{Lemma}

\newcommand{\lemitemref}[2]{Lemma~\hyperref[#2]{\ref*{#1}~(\ref*{#2})}}
\usepackage{newunicodechar}
\newunicodechar{ℝ}{\mathbb{R}}
\newunicodechar{κ}{\kappa}
\newunicodechar{λ}{\lambda}
\newunicodechar{μ}{\mu}
\newunicodechar{ν}{\nu}
\newunicodechar{σ}{\sigma}
\newunicodechar{ε}{\varepsilon}
\newunicodechar{∇}{\nabla}
\newunicodechar{Δ}{\Delta}
\newunicodechar{φ}{\varphi}
\newunicodechar{τ}{\tau}
\newunicodechar{ρ}{\rho}
\newunicodechar{Φ}{\Phi}
\newunicodechar{∞}{\infty}
\newunicodechar{ψ}{\psi}
\newunicodechar{π}{\pi}
\newunicodechar{γ}{\gamma}
\newunicodechar{∂}{\partial}
\newunicodechar{ω}{\omega}
\newunicodechar{β}{\beta}
\newunicodechar{ℕ}{\mathbb{N}}
\newunicodechar{δ}{\delta}
\newunicodechar{η}{\eta}
\newunicodechar{α}{\alpha}
\newunicodechar{θ}{\theta}

\newcommand{\ep}{\varepsilon}

 \newcommand{\tmax}{T_{\mathrm{max}}}
  \newcommand{\Tmax}{T_{\mathrm{max}}}
    \newcommand{\Tmaxk}{T_{\mathrm{max},k}}
 
 \newcommand{\lp}[2]{\|#2\|_{L^{#1}(\Omega)}}
 \newcommand{\Lom}[1]{L^{#1}(\Omega)}
 \newcommand{\Ombar}{\overline{\Omega}}
 
 \newcommand{\Om}{\Omega}

 \newcommand{\io}{\int_\Omega}

 \newcommand{\kl}[1]{\left( #1 \right)}
 \newcommand{\ol}{\overline}
\newcommand{\dx}{\,\mathrm{d}x}
\newcommand{\ds}{\,\mathrm{d}s}
\newcommand{\dt}{\,\mathrm{d}t}

\newcommand{\dr}{\,\mathrm{d}r}

\newcommand{\drho}{\,\mathrm{d}\rho}

 \newcommand{\hp}{\hphantom}
 \newcommand{\pe}{\mathrel{\hp{=}}}
\newcommand{\R}{\mathbb{R}}

\newcommand{\N}{\mathbb{N}}
\newcommand{\mc}[1]{\mathcal{#1}}
\newcommand{\ur}[1]{\mathrm{#1}}
\newcommand{\ure}{\ur e}
\newcommand{\ddt}{\frac{\mathrm{d}}{\mathrm{d}t}}

 \newcommand{\eps}{\varepsilon}
 \newcommand{\intom}{\int_\Omega}
\newcommand{\defs}{\coloneqq}
\newcommand{\sfed}{\eqqcolon}
 \newcommand{\D}{\mathrm D}
 \newcommand{\f}[2]{\frac{#1}{#2}}
\newcommand{\downto}{\searrow}
\newcommand{\calS}{\mathcal{S}}
\newcommand{\calF}{\mathcal{F}}
\newcommand{\calD}{\mathcal{D}}

\newcommand{\norm}[2][]{\|#2\|_{#1}}
\newcommand{\set}[1]{\left\{#1\right\}}
\newcommand{\defeq}{\colonequals}
\newcommand{\tu}{u}
\newcommand{\tv}{v}
\newcommand{\tf}{\widetilde{f}}
\newcommand{\tg}{\widetilde{g}}
\newcommand{\nn}{\nonumber}
\newcommand{\uk}{u_{0k}}
\newcommand{\vk}{v_{0k}}
\newcommand{\hatuk}{\hat{u}_{0k}}

\newcommand{\kTMI}{k_\mathrm{TMI}}

\usepackage{authblk}

\author[1,2]{Mario~Fuest\footnote{e-mail: fuest@ifam.uni-hannover.de, ORCID: 0000-0002-8471-4451}}
\author[1]{Johannes~Lankeit\footnote{e-mail: lankeit@ifam.uni-hannover.de, ORCID: 0000-0002-2563-7759}}
\author[3]{Masaaki~Mizukami\footnote{e-mail: masaaki.mizukami.math@gmail.com, ORCID: 0000-0002-5496-5129}}

\affil[1]{Leibniz Universität Hannover, Institut für Angewandte Mathematik, \protect\\ Welfengarten 1, 30167 Hannover, Germany}
\affil[2]{Institut für Mathematik, Universität Kassel, \protect\\ Heinrich-Plett Str.\ 40, 34132 Kassel, Germany}
\affil[3]{Department of Mathematics, Faculty of Education, 
Kyoto University of Education, \protect\\ 1, Fujinomori, Fukakusa, Fushimi-ku, Kyoto 612-8522, Japan} 

\date{}

\title{Blow-up in the fully parabolic Keller--Segel system with logistic source}

\begin{document}
\setkomafont{title}{\normalfont\Large}
\maketitle

\KOMAoptions{abstract=true}
\begin{abstract}
\noindent
Making energy-based blow-up arguments feasible for chemotaxis systems with logistic source terms for the first time, we prove that finite-time blow-up may take place in the radially symmetric setting of the Keller--Segel type system
\begin{align*}
  \begin{cases}
    u_t = \Delta u - \nabla \cdot (u \nabla v) + \lambda u - \mu u^\kappa, \\
    v_t = \Delta v - v + u,
  \end{cases}
\end{align*}
in the bounded domain $\Omega=B_R(0)\subset \mathbb R^n$, $R>0$, under Neumann boundary conditions and for constant coefficients $\lambda$, $\mu$ and $\kappa\in[1,\frac{n}{n-1})$ in the case of $n\ge 3$ and, in the case of $n=2$, for space-dependent functions $\lambda,\mu$, particularly satisfying $\mu (x)\le C|x|^\beta$, under the assumption $\kappa \in[1,1+\frac{\beta}2)$ depending on the spatial growth of $\mu$. \\
The article contains a finite-time blow-up result for the classical Keller--Segel system (i.e., $\lambda=\mu=0$), $n\ge 2$, with simplified proof.
\\[5pt]
 \textbf{Mathematics Subject Classification (MSC 2020):} 35B44; 35A23; 35K55; 35K51; 92C17
%
\end{abstract}

\section{Introduction}
Chemotaxis systems are model problems for self-organization \cite{painter_selforganisation},
teetering on the brink between
global solvability and
explosions (“blow-up”) of solutions as the most striking form of spontaneous emergence of structure. Accordingly, the study of their blow-up, mainly, whether it takes place at all, has been a centrepiece of their analysis, and for the classical Keller--Segel system (featuring some cell density $u$ and concentration $v$ of a chemical signal) as their most prototypical representative, i.e.,
\begin{align}\label{prob}
  \begin{cases}
    u_t = \Delta u - \nabla \cdot (u \nabla v) + \lambda u - \mu u^\kappa, & x \in \Omega,\, t > 0, \\
    v_t = \Delta v - v + u, & x \in \Omega,\, t > 0, \\
    \partial_\nu u = \partial_\nu v = 0, & x \in \partial \Omega,\, t > 0, \\
    u(\cdot, 0) = u_0,\, v(\cdot, 0) = v_0, & x \in \Omega
  \end{cases}
\end{align}
with $\lambda = \mu = 0$, huge progress has been made in this regard over the last decades (see, e.g., 
the surveys \cite{BBTW,lanwin_survey_facing} and parts of the discussion below).

If, however, source terms of logistic type are added (i.e.,  $\lambda,\mu >0$ in \eqref{prob}),
as might be done from a desire to account for proliferation of the cells,
mathematical knowledge is much further restricted, especially in the fully parabolic case, which we are interested in.
The reason for this lies in the techniques of proof used to secure the occurrence of blow-up.

\textbf{Blow-up techniques for chemotaxis systems.}
In specific simpler systems, it is possible to cleverly construct blow-up solutions by perturbation arguments, cf.\ \cite{HV,raphael_schweyer,davila_etal,collot_ghoul_masmoudi_nguyen,BuseghinDavilaDelPinoMusso}; recently, such a construction has even been carried out for the parabolic--elliptic system with quadratic degradation $-\mu u^2$ in $\R^3$ for the optimal range $\mu \in (0, \frac13)$ in \cite{LiuWangZhouFiniteTimeBlowup2025}. More robust blow-up techniques that are potentially extensible to less special initial data and thus more application-oriented situations are given by the following.

One of the first basic ideas to achieve a blow-up result proceeds along the lines pioneered by Jäger and Luckhaus \cite{JL} and Biler et al.~\cite{biler_hilhorst_nadzieja}.
Turning to a radially symmetric setting in the domain $B_R(0)\subset \R^n$, the cumulated mass
\begin{equation*}
 w(s,t) = \int_0^{s^{\f1n}} \rho^{n-1} u(\rho,t)\drho, \qquad s\in[0,R^n], t\in[0,T),
\end{equation*}
is considered and seen to transform the simplified Keller--Segel system
\begin{equation*}
  \begin{cases}
    u_t = \Delta u - \nabla \cdot (u \nabla v), \\
    0 = \Delta v - m(t) + u,
  \end{cases}
\end{equation*}
with $m(t)=\f1{|\Om|}\io u(t)$,
into a scalar parabolic equation, where either parabolic comparison arguments or tracing the evolution of functionals like
\begin{equation}\label{eq:functionalofmassfunctional}
 \Phi (t)=\int_0^{R^n} w(s,t)\ds, \qquad t\in[0,T),
\end{equation}
can show nonexistence of bounded classical solutions, \cite{biler_hilhorst_nadzieja}.

This approach is flexible in that it can also be adapted -- for example, by inserting a spatial weight in the integrand in \eqref{eq:functionalofmassfunctional} -- to scenarios involving, e.g., nonlinear diffusion \cite{lin_mu_zhong,BFL_relaxed}, flux-limitation \cite{bellomo_win_fluxlimitbu}, sublinear sensitivity \cite{tanaka_yokota} and indirect signal production \cite{taowin_indirectbu,fuest_lankeit_tanaka}.
It even applies to the logistic growth system, see \cite{win_logisticbuhigherdim,win_ZAMP,BFL_relaxed,fuest_approaching}, but crucially seems to rely on ellipticity of the second equation.

The second important technique for proving blow-up is the second moment method (e.g., \cite{biler_nadzieja,nagai2001}), which, starting from the evolution of the second moment functional $\io |x-x_0|^2 u(x)\dx$, derives a differential inequality finally contradicting nonnegativity of said functional. Here, in order to employ a symmetrization procedure, the second component $v$ appearing in the taxis term is written in terms of $u$ via a Green's function for the second equation, again relying on ellipticity of the second equation (see also \cite{tao_wang,biler_zienkiewicz}).

It seems that neither of these techniques on its own can cope with fully parabolic Keller--Segel systems.
(The only exceptions seem to be situations where a lower bound for an energy of the form \eqref{energy-functional} below is available, as this implies a space-time bound for $v_t^2$ and thus opens the door for perturbations of techniques for parabolic--elliptic systems; see, for instance, \cite{CieslakLaurencotFiniteTimeBlowup2010}.)

\textbf{Energy-based blow-up reasoning.}
The major remaining technique, successfully employed for the classical Keller--Segel system, proceeds as follows:
Considering the functional
\begin{equation}\label{energy-functional}
 \calF(u,v)=\io u\ln u - \io uv + \f12 \io |\nabla v|^2 + \f12 \io v^2
\end{equation}
(from, e.g., \cite{NSY,GajewskiZachariasGlobalBehaviourReactiondiffusion1998}),
one can observe that, along trajectories of solutions $(u,v)$,
\begin{equation}\label{energyidentity}
 \ddt \calF(u,v) + \calD(u,v) = 0
\end{equation}
is satisfied with certain nonnegative dissipation terms
\begin{equation}\label{def:D}
\calD(u,v) \defs \io |\Delta v-v+u|^2 + \io u|\nabla (\ln u-v)|^2,
\end{equation}
 whereas the possible values of $\calF$ on the set of steady states are bounded from below by a constant $-K\in \R$.
Assuming a global, bounded solution, however, would yield convergence of the solution to such a steady state -- on account of finiteness of $\int_0^\infty \calD(u(\cdot,t),v(\cdot,t)) \dt$, at least along a sequence of times --, but the decrease of $\calF$ and a possible start at $\calF(u_0,v_0)<-K$ at the initial data $(u_0,v_0)$ then results in a contradiction. Hence solutions must blow up in finite or infinite time, \cite{horstmann_wang}.

Attempting the same energy approach in the full system \eqref{prob} including logistics already at this point exhibits a problem:
An additional term of the form
\(
 +\io \mu u^{\kappa}v
\)
arises on the right-hand side of \eqref{energyidentity} (along with a few less critical additional terms). Even under the assumed boundedness of solutions, this turns \eqref{energyidentity} into
\begin{equation}\label{quasienergy}
 \ddt \calF(u,v) + \calD(u,v) \le C
\end{equation}
for some positive constant $C$, and decrease of $\calF$ is no longer guaranteed, which seemed crucial in the previous argument.

Fortunately, a further refinement of this reasoning (see, e.g., \cite{win_bu_higherdim,cieslak_stinner_12,mizowin,mizo_JMPA}; applicable in radially symmetric settings)
relates the dissipation terms $\calD$ with a superlinear power of the energy, so that \eqref{energyidentity} (for \eqref{prob} with $\lambda = \mu =0$) turns into
\[
 \ddt \left[-\calF(u,v) \right]\ge (-\calF(u,v) - C)_+^{\frac{1}{1-ε}}
\]
with some $ε\in(0,1)$, which by ODE arguments implies blow-up of $- \calF(u,v)$ (and thus of $(u,v)$) after finite time already whenever $\calF$ evaluated at the initial data is sufficiently negative.

In principle, this reasoning can still cope with a change from \eqref{energyidentity} to \eqref{quasienergy} (an observation crucially relied on in the blow-up result \cite{lan_attr_rep} for the fully parabolic attraction--repulsion chemotaxis system) and thus with the addition of growth restrictions of logistic type.

Now, however, the proof no longer rests on a boundedness assumption and treatment of the term $+\io \mu u^{\kappa}v$ becomes crucial in making \eqref{prob} accessible to this method of proof.

\textbf{Main results.}
For the case of $n\ge3$, we will show that this additional term can be controlled by a sublinear power of $\calD(u,v)$, which finally yields blow-up for certain $\kappa > 1$.
More precisely, we will always assume
\begin{equation}\label{ass:domain}
  R>0, \qquad \Omega = B_R(0)\subset ℝ^n
\end{equation}
and consider initial data
\begin{align}\label{eq:init_data}
  \begin{cases}
    u_0\in C^0(\Ombar) \setminus \{0\} \text{ being radially symmetric and nonnegative and } \\
    v_0 \in W^{1, \infty}(\Omega) \text{ being radially symmetric and nonnegative}.
  \end{cases}
\end{align}

Our main result regarding \eqref{prob} with constant $\lambda, \mu$ then reads as follows.
\begin{thm}\label{th:bu_constant_mu}
  Suppose \eqref{ass:domain} and let $\lambda, \mu$ be positive constants.
  If $n \ge 3$ and $\kappa \in [1, \frac{n}{n-1})$,
  then for every $m > 0$, there exist $(u_0, v_0)$ satisfying \eqref{eq:init_data} as well as $\intom u_0 = m$ such that the following holds:
  There exist $\tmax \in (0, \infty)$ and a classical solution $(u, v) \in C^{2, 1}(\Ombar \times (0, \tmax)) \cap C^0(\Ombar \times [0, \tmax))$ of \eqref{prob}
  blowing up at $\tmax$ in the sense that $\limsup_{t \nearrow \tmax} \|u(\cdot, t)\|_{L^\infty(\Omega)} = \infty$.
\end{thm}
\begin{proof}
  This follows from Corollary~\ref{lem:strongerBUthm-higherdim}.
\end{proof}

In particular for the two-dimensional setting, we allow for spatial dependence of the parameter functions and assume that
\begin{equation}\label{ass:lambdamy}
  \begin{cases}
    \lambda, \mu\in C^{θ}(\ol{\Omega}) \text{ for some $θ>0$ are radially symmetric and for all $x\in \Om$ satisfy} \\
    0 \le \lambda (x) \le C_\lambda |x|^{β_{λ}} \text{ and }
    0\le \mu (x) \le C_\mu |x|^{β} \text{ with some $C_\lambda,C_\mu>0$ and some $β_{λ}, β\ge 0$.}
  \end{cases}
\end{equation}

We then prove:
\begin{thm}\label{mainthm1}
  Let $n\ge 2$, \eqref{ass:domain} and \eqref{ass:lambdamy}. Suppose
  \begin{alignat*}{4}
                 1 \le \kappa & < 1 + \frac{β}{2},   &&\quad β_{λ} > 0,   &&\quad m > 8 \pi && \qquad \text{if $n = 2$} \\[0.5em]
    \text{or} \qquad 1 \le \kappa & < 1+\f{β+n}{n(n-1)}, &&\quad β_{λ} \ge 0, &&\quad m > 0     && \qquad \text{if $n \ge 3$}.
  \end{alignat*}
  Then there exist $(u_0,v_0)$ as in \eqref{eq:init_data} with $\io u_0 = m$, $\tmax \in (0, \infty)$ 
  and a classical solution $(u, v) \in C^{2, 1}(\Ombar \times (0, \tmax)) \cap C^0(\Ombar \times [0, \tmax))$ of \eqref{prob}
  with $\limsup_{t \nearrow \tmax} \|u(\cdot, t)\|_{L^\infty(\Omega)} = \infty$.
\end{thm}
\begin{proof}
 This is a consequence of Theorem~\ref{lem:BUThm-2d-version-II}.
\end{proof}
We note that the requirement $m>8π$ is natural, as even for the classical Keller--Segel system (\eqref{prob} with $λ=μ=0$), solutions are globally bounded in the two-dimensional radially symmetric setting whenever $m<8π$ (cf.\ \cite{NSY}).
Moreover, for constant $\mu > 0$ and $\kappa = 2$, no blow-up occurs in \eqref{prob} in the two-dimensional setting (see \cite{OTYM} and also \cite{FuestEtAlLocationBlowupPoints2025}), hence a requirement excluding the case of $β=0$ seems natural.
As to the assumption on $\kappa$ if $n = 2$, we note that, up to equality, we recover the condition obtained for a parabolic--elliptic simplification in \cite{fuest_logistic_bu}.

\textbf{Streamlined blow-up proofs for the classical Keller--Segel system.}
The choice $λ=μ=0$ is admissible in Theorems~\ref{mainthm1} and \ref{lem:BUThm-2d-version-II}; hence, we recover the main results of \cite{win_bu_higherdim} ($n\ge3$) and \cite{mizowin} ($n=2$) on blow-up in the classical Keller--Segel system as special cases, see Theorem~\ref{thm:KSclassical}.
Moreover, in both cases, the corresponding proofs are significantly shortened, see the discussion in Section~\ref{sec:withoutlogistics}.

\textbf{Key new ingredient: pointwise estimates depending on $\calD(u,v)$.}
The main step in our argument is an estimate of the form $\io μu^{κ}v\le\f12\calD(u,v)+C$, which essentially yields \eqref{quasienergy} without any boundedness assumption.
To this end, we improve pointwise estimates of the form
\begin{equation*}
  u(r) \le C_1 r^{-γ_1} + C_2 r^{-γ_2} \calD(u,v) \qquad \text{for all } r\in(0,R)
\end{equation*}
(and similar ones for $v$) obtained by Mizoguchi \cite{MizoguchiCriterionInitialEnergy2020} for $n\in\{3,4\}$ with respect to their dependence on $\calD(u,v)$ and extend them to all $n\ge3$ (see Section~\ref{sec:pointwise-estimates}),
and complement them with estimates of this form with $C_2=0$, but larger $γ_1$, obtained in \cite{WinklerBlowupProfilesLife2020}.
These are then used to control $\io μu^{κ}v$ (see Sections~\ref{sec:ioukappav} and \ref{sec:DI-and-BU}), where for non-constant $μ$, an upper bound $μ(x)\le C_{μ}|x|^{β}$ helps to compensate the singularity of $u$ at the origin and thereby allows for larger $κ$.

\textbf{Plan of the paper.}
In Section~\ref{sec:notation}, we introduce some notation and collect basic properties, Section~\ref{sec:pointwise-estimates} prepares pointwise estimates for solutions that depend on $\calD(u,v)$, which in Section~\ref{sec:ioukappav} are used to control $\io u^{κ}v$ in dimensions $n\ge 3$. Again continuing from a result of Section~\ref{sec:pointwise-estimates}, Section~\ref{sec:2d} will be concerned with estimating $\calF(u,v)$ by $\calD(u,v)$ in the two-dimensional setting, shortening the proof of \cite{mizowin}.
Section~\ref{sec:DI-and-BU} then turns the previously prepared estimates into a differential inequality and blow-up results. Section~\ref{sec:withoutlogistics} is concerned with the classical Keller--Segel system.  In Section~\ref{sec:initdata}, finally, we consider the construction of those initial data needed in the blow-up proofs.

\section{Notation and preliminaries}\label{sec:notation}

We will often require $n \ge 1$, \eqref{ass:domain} and
\begin{equation}\label{ass:Sparameters}
 m_u>0, m_v>0, B>0, γ>0.
\end{equation}

We will then deal with functions belonging to the following sets:
\begin{align}
&\calS_0\defs \{(\tu,\tv) \in C^1(\ol{\Omega})\times C^2(\ol{\Omega}) \mid \tu>0,\, \tv \ge 0 \mbox{ in }\Ombar \ \mbox{and } \tu,\,\tv \mbox{ are radially symmetric}
\},\nn \\
&\calS(m_u,m_v,B,γ)\defs \left\{(\tu,\tv)\in \calS_0 \;\middle\vert\;\intom \tu \le m_u, \,
  \intom \tv \le m_v, \,
  \tv(r) \le B r^{-\gamma} \text{ for all $r \in (0, R)$}\right\},
  \label{def:SmmBg}
\end{align}
where \eqref{ass:Sparameters} is assumed to be satisfied and where, as below in general, we do not distinguish between $u,v\colon \Ombar\to ℝ$ and $u,v\colon[0,R]\to ℝ$.
Note that for suitable $γ, m_u, m_v, B > 0$, the set $\calS(m_u,m_v,B,γ)$ contains, up to any fixed finite time, all solutions emanating from initial data that satisfy certain bounds (see Lemma~\ref{lem:solutionsremaininS}), and that these bounds are compatible with arbitrarily large negative energy (see Section~\ref{sec:initdata}).

\begin{notation}
 For $(\tu,\tv)\in \calS_0$, we define
\begin{align}
  \tilde{f}&\defs  \Delta \tv - \tv + \tu,
  \qquad&  f&\defs r^{1-n}(r^{n-1} v_r)_r - v + u, \quad r\in (0,R) \label{Def;f}\\
  \tilde{g}&\defs  \frac{\nabla \tu}{\sqrt{\tu}} - \sqrt{\tu}\nabla \tv,
  \qquad&
  g&\defs  \frac{u_r}{\sqrt{u}} - \sqrt{u} v_r, \quad r\in (0,R) \label{Def;g} \\
  U(r) &\defs  \int_0^r \rho^{n-1} u(\rho) \drho, \quad r\in[0,R] \label{Def;U} \\
  V(r) &\defs  \int_0^r \rho^{n-1} v(\rho) \drho, \quad r\in[0,R] \label{Def;V} \\
  F(r) &\defs  \int_0^r \rho^{n-1} f(\rho) \drho, \quad r\in[0,R] \label{Def;F}
\end{align}
\end{notation}

\begin{lem}
 Let $n\ge 1$ and \eqref{ass:domain} and let us denote $ω_n=|∂B_1|$. Then for $(\tu,\tv)\in \calS_0$,
 \[
  U(0)=0,\quad U(R)=ω_n^{-1}\norm[\Lom1]{u}
 \]
 and
 \begin{align}\label{esti;UV}
  0\le U(r) \le \frac{\lp{1}{u}}{ω_n},\qquad V(r) \le \frac{\lp{1}{v}}{ω_n},\quad r\in [0,R].
\end{align}
Moreover, $\calD$ from \eqref{def:D} can be written as
\begin{equation}\label{calD-abbr}
 \calD(\tu,\tv)=\norm[\Lom2]{\tf}^2+\norm[\Lom2]{\tg}^2,
\end{equation}
and for $(Φ,φ)\in\{(U,u),(V,v),(F,\tf)\}$  we have
\begin{equation}\label{esti;UVFbynorm}
 |Φ(r)|\le (nω_n)^{-\f12} r^{\f n2} \norm[\Lom2]{φ}\qquad \text{for every } r\in[0,R].
\end{equation}
\end{lem}
\begin{proof}
 The estimate in \eqref{esti;UV} follows from positivity of $u$ and integration; \eqref{calD-abbr} is a direct  consequence of \eqref{Def;f} and \eqref{Def;g}, and \eqref{esti;UVFbynorm} results from the definitions \eqref{Def;U}, \eqref{Def;V}, \eqref{Def;F} and Hölder's inequality by
 \[
  |Φ(r)|=\f1{ω_n} \left|\int_{B_r} φ\right| \le ω_n^{-1} |B_r|^{\f12} \norm[\Lom2]{φ}=(nω_n)^{-\f12} r^{\f n2} \norm[\Lom2]{φ}, \qquad r\in[0,R].
  \qedhere
 \]
\end{proof}

\section{Pointwise estimates depending on \tops{$\mc D(u, v)$}{D(u,v)}}\label{sec:pointwise-estimates}
As a key ingredient for proving Theorem~\ref{th:bu_constant_mu},
we will derive pointwise estimates for $u$, $U$ and $v$ in terms of $\calD(u, v)$ but otherwise independently of the precise choice of $(u,v) \in\calS(m_u, m_v, B, \gamma)$.
For $n \in \{3, 4\}$, such bounds have been obtained by Mizoguchi (see \cite[Lemma~5.2]{MizoguchiCriterionInitialEnergy2020} and \cite[(5.17)]{MizoguchiCriterionInitialEnergy2020}).
(Even earlier, a related computation has been a crucial part of the blow-up proof in \cite{mizowin} for the two-dimensional setting,
see in particular \cite[Section~3]{mizowin}. Its counterpart in the present article is Lemma~\ref{lem:2dcase:r2u} below; the differences from the higher-dimensional case are discussed in Remark~\ref{rem:nonsingularin2d}.
Moreover, corresponding estimates for $U$ and $v$ in all dimensions $n \ge 3$ have very recently been derived in \cite[proof of Lemma~3.2]{LinZhangFinitetimeBlowupCriterion2026}.)

We not only extend these bounds to cover all $n \ge 3$ but also aim to optimize the dependency on $\mc D(u, v)$.
The latter is not of much concern for \cite{MizoguchiCriterionInitialEnergy2020} and \cite{LinZhangFinitetimeBlowupCriterion2026},
which eventually consider a sequence $(u(\cdot, t_k), v(\cdot, t_k))$ along which $\mc D(u_k, v_k) \to 0$
and may hence neglect terms involving $\mc D(u_k, v_k)$.
However, our subsequent analysis builds upon the estimates proven in this section 
for controlling $\io \mu u^\kappa v$ by $C (1 + \mc D(u, v))^{1-\eps}$ in Section~\ref{sec:ioukappav} below --
and is hence sensitive to the precise dependence on $\mc D(u, v)$.

The argument pursued below rests on unfolding the definitions of $f$ and $g$, the fundamental theorem of calculus and Hölder's inequality.
This first gives a bound for $v$ and $V$ in terms of $U$ and $\calD(u,v)$, and subsequently a bound for $u$ and $U$ in terms of $V$ and $\calD(u,v)$.
Starting from the trivial bound $U\le C$, alternating these steps improves the estimates until, after a number of steps depending on $n$, no further improvement is obtained.
As it turns out, however, it is more convenient to instead base intermediate estimates on the value $M$ introduced in the definition below
and then to close the argument by bounding $M$ in terms of $\calD(u, v)$.
\begin{df}\label{def:M}
Let $n\ge 3$, \eqref{ass:domain}, \eqref{ass:Sparameters}. For $(u,v)\in \calS_0$ we introduce
\begin{align*}
  M \defs
  \begin{cases}
   \displaystyle \sup_{r \in (0, R)} r^{-1} U(r),           & n = 3, \\
   \displaystyle \sup_{r \in (0, R)} r^{-\frac{n}{2}} U(r), & n \ge 4.
  \end{cases}
\end{align*}
\end{df}
On account of \eqref{esti;UVFbynorm}, $M$ is finite and hence well-defined. 
In Lemma~\ref{lm:r2u_est} below, we will inter alia prove the estimate $U \le C r^{\min\{n-2, \frac{n}{2}\}} + C r^{\frac{n}{2}} \calD^\frac12(u, v)$ for all $r \in (0, R)$ and some $C > 0$,
which implies $M \le C + C \calD^\frac12(u, v)$.
This explains the choice of exponents on $r$ in the definition above; they equal $-\min\{n-2, \frac n2\}$.

As already indicated, we begin by estimating $v$ and then $V$ in terms of $M$ and $\mc D(u, v)$.
\begin{lem}\label{lm:vr_U_F_V}
Let $n\ge1$, \eqref{ass:domain}. Then for all $(\tu,\tv)\in \calS_0$,
  \begin{align*}
    v_r(r) = -r^{1-n} (U(r) - F(r) - V(r))\qquad \text{for all $r \in (0, R)$}.
  \end{align*}
\end{lem}
\begin{proof}
  We multiply $-\rho^{1-n} (\rho^{n-1} v_r)_r = u - f - v$ with $\rho^{n-1}$ and integrate over $(0, r)$.
\end{proof}

\begin{lem}\label{lm:v_lnr_est_M}
Let $n\ge 3$, \eqref{ass:domain}, \eqref{ass:Sparameters}.
  There exists $C > 0$ such that for all $(\tu,\tv)\in\calS(m_u,m_v,B,γ)$,
  \begin{align*}
    v(r) \le C
    \begin{cases}
      1 + (|\ln r| + 1) M + \mc D^\frac12(u, v),     & n = 3, \\
      1 + (|\ln r| + 1) (M + \mc D^\frac12(u, v)),  & n = 4, \\
      1 + r^{2-\frac n2} (M + \mc D^\frac12(u, v)), & n > 4, \\
    \end{cases}
  \end{align*}
  for all $r \in (0, R)$. For $n=3$, we moreover note
  \begin{equation}\label{eq:v_lnr_est_M_special}
   v(r)\le C(1 + \mc D^\frac12(\tu, \tv)) + \int_r^R \rho^{-2}U(\rho)\drho\qquad \text{for all } r\in(0,R).
  \end{equation}
\end{lem}
\begin{proof}
With Lemma~\ref{lm:vr_U_F_V} and \eqref{def:SmmBg}, for each $r\in (0,R)$ we write 
  \begin{align*}
          v(r)
    =    v(R) - \int_r^R v_r(\rho) \drho
     \le  B R^{-\gamma}
          + \int_r^R \rho^{1-n} U(\rho) \drho
          + \int_r^R \rho^{1-n} |F(\rho)| \drho,
          \end{align*}
 insert that $U(r)\le r^{\f n2}M$ ($n\ge 4$) or $U(r)\le rM$ ($n=3$) by Definition~\ref{def:M} and use \eqref{esti;UVFbynorm} to estimate
\[
 v(r)\le  B R^{-\gamma}
          + (M + (nω_n)^{-\frac12} \norm[\Lom2]{\tf}) \int_r^R \rho^{1-\frac n2} \drho, \qquad r\in(0,R),\qquad (n\ge 4)
\]
or
\[
 v(r)\le  B R^{-\gamma}
+  \int_r^R \rho^{-1}  \underbrace{\rho^{-1}U(\rho)}_{\le M} \drho
          + (nω_n)^{-\frac12} \norm[\Lom2]{\tf} \int_r^R \rho^{-\f12} \drho, \qquad r\in(0,R), \qquad (n=3).
\]
Since $\norm[\Lom2]{\tf}\le \calD^{\f12}(\tu,\tv)$ by \eqref{calD-abbr} and
$\int_r^R ρ^{1-\f n2} \drho\le \f{2}{n-4} r^{2-\f n2}$ for $n>4$, $\int_r^R ρ^{-1} \drho\le \ln R +|\ln r|$ and $\int_r^R ρ^{-\f 12} \drho\le 2\sqrt{R}$, the statement follows.
\end{proof}

\begin{lem}\label{lm:V_est_M}
Let $n\ge 3$, \eqref{ass:domain}, \eqref{ass:Sparameters}.
  For all $\eps > 0$, there exists $C_\eps > 0$ such that for all $(\tu,\tv)\in \calS(m_u,m_v,B,γ)$,
  \begin{align*}
    V^2(r) \le \left( \eps M^2 + \eps \mc D(u, v) + C_\eps \right) r^{n}
  \end{align*}
  for all $r \in (0, R)$.
\end{lem}
\begin{proof}
  Since $r^{\frac n2-1}(1+|\ln r|)$ is bounded on $(0,R)$, Lemma~\ref{lm:v_lnr_est_M} entails that there is $c_1>0$ such that $v \le c_1(1+M + \mc D^\frac12(u, v)) r^{1-\frac{n}{2}}$ for all $r \in (0, R)$.
  Thus, we obtain
  \begin{align*}
        V(r)
    &=  \int_0^r \rho^{n-1} v \drho
    \le c_1 \left(1+M + \mc D^\frac12(u, v)\right) \int_0^r \rho^{\frac{n}{2}} \drho
    \le c_1 \left(1+M + \mc D^\frac12(u, v)\right) r^\frac{n+2}{2}
  \end{align*}
  for all $r \in (0, R)$,
  whence upon squaring
  \begin{align*}
    V^2(r) \le 3 c_1^2 \left(1+ M^2 + \mc D(u, v) \right) r^{n+2}
    \qquad \text{for all $r \in (0, R)$}.
  \end{align*}
  We now choose $r_0 \in (0, R)$ so small that $r_0^2 \le \frac{\eps}{3c_1^2}$,
  then
  \begin{align*}
    V^2(r) \le \left(\eps+ \eps M^2 + \eps \mc D(u, v) \right) r^{n}
    \qquad \text{for all $r \in (0, r_0)$}.
  \end{align*}
  As moreover, with $c_2=\frac{m_v^2}{\omega_n^2}$, by \eqref{esti;UV}, $V^2 \le c_2 =c_2 r^{-n} r^n \le c_2 r_0^{-n} r^n$ for all $r \in [r_0, R)$, we obtain the statement.
\end{proof}

Next, we also make use of the definition of $g$ to obtain bounds for $u$ and $U$.
The following lemma is essentially already contained in the proof of \cite[Lemma~5.2]{MizoguchiCriterionInitialEnergy2020}
(see also \cite[Lemma~3.1]{mizowin} for the two-dimensional version), but we choose to give the short proof here for the sake of completeness.
\begin{lem}\label{lem:r2u}
 Let $n\ge 1$, \eqref{ass:domain}, \eqref{ass:Sparameters}. Then for all $(\tu,\tv)\in\calS(m_u,m_v,B,γ)$,
 \begin{align}\label{eq:r2u}
          r^{2} u(r)
    &\le  - \frac12 [r^{2-n} U(r)]^2
          + (2n-2) r^{2-n} U(r) \nn \\
    &\pe  +\, r^{4-2n}U(r) V(r)
          + (nω_n)^{-\frac12} r^{4-\frac32n} U(r) \|\tf\|_{\Lom2}
          + ω_n^{-\f12} r^{3-n} U^\frac12(r) \|\tg\|_{\Lom2}
 \end{align}
  for every $r\in(0,R)$.
\end{lem}
\begin{proof}

  Let $r \in (0, R)$.
  By the definition of $g$ and Hölder's inequality,
  \begin{align*}
        \int_0^r \rho^{2n-2} (u_r - uv_r) \drho
    =   \int_0^r \rho^{2n-2} u^\frac12 g \drho
    \le r^{n-1} U^\frac12(r) \Big(\int_0^r \rho^{n-1} g^2 \drho\Big)^{\frac12} \le ω_n^{-\f12} r^{n-1} U^{\f12}(r)\norm[\Lom2]{g}.
  \end{align*}
  On the other hand,
  \begin{align*}
        \int_0^r \rho^{2n-2} u_r \drho
    =   r^{2n-2} u(r) - 0 - (2n-2) \int_0^r \rho^{2n-3} u \drho
    \ge r^{2n-2} u(r) - (2n-2) r^{n-2} U(r)
  \end{align*}
  and, 
  by Lemma~\ref{lm:vr_U_F_V}, the identity $U_r=r^{n-1}u$ and \eqref{esti;UVFbynorm},   
  \begin{align*}
          \int_0^r \rho^{2n-2} uv_r \drho
    &=    - \int_0^r \rho^{n-1} u U \drho
          + \int_0^r \rho^{n-1} u F \drho
          + \int_0^r \rho^{n-1} u V \drho \\
    &\le  -\frac12 U^2(r)
          + (nω_n)^{-\frac12} r^{\frac n2} U(r)\norm[\Lom2]{\tf}
          + U(r) V(r).
  \end{align*}
  In combination, we obtain
  \begin{align*}
        r^{2n-2} u(r)
    \le &- \frac12 U^2(r)
        + (2n-2) r^{n-2} U(r)
        + U(r) V(r)\\
        &+ (nω_n)^{-\frac12} r^{\frac n2} U(r) \norm[\Lom2]{\tf}
        + ω_n^{-\f12} r^{n-1} U^\frac12(r) \norm[\Lom2]{\tg}
  \end{align*}
and \eqref{eq:r2u} results after multiplication by $r^{4-2n}$.
\end{proof}

\begin{remark}\label{rem:nonsingularin2d}
 For $n=2$, the coefficient $r^{2-n}$ of $U$ in the first term on the right of \eqref{eq:r2u} is not singular, and it is reasonable to just bound $U$ by a constant in the remaining terms.
 In higher dimensions, however, we can use Young's inequality and absorb some powers of $r$ in this singular factor, and in turn obtain better exponents at $r$ in the coefficients of $\mathcal D$.
\end{remark}

We next combine Lemma~\ref{lem:r2u} with Lemma~\ref{lm:V_est_M} to obtain bounds for $u$, $U$ and $M$ in terms of $\calD(u,v)$ in Lemma~\ref{lm:r2u_est}, which together with Lemma~\ref{lm:v_lnr_est_M} then also entail such a bound for $v$ in Lemma~\ref{lm:v_lnr_est}.

\begin{lem}\label{lm:r2u_est}
  Let $n\ge 3$, \eqref{ass:domain}, \eqref{ass:Sparameters}.
  There exists $C > 0$ such that for all $(\tu,\tv)\in \calS(m_u,m_v,B,γ)$,
  \begin{align*}
    r^2 u(r) + r^{4-2n} U^2(r) \le
    \begin{cases}
      C + C r \mc D(u, v),               & n = 3, \\
      C r^{4-n} + C r^{4-n} \mc D(u, v), & n \ge 4,
    \end{cases}
    \qquad \text{for all $r \in (0, R)$}.
  \end{align*}
  Moreover, $M \le C \mc D^\frac12(u, v)+C$.
\end{lem}
\begin{proof}
  Employing Young's inequality in \eqref{eq:r2u}, we  see that for all $r\in(0,R)$,
  \begin{align*}
          r^{2} u(r)
    &\le  - \frac12 [r^{2-n} U(r)]^2
          + (2n-2) r^{2-n} U(r)
          + r^{4-2n}U(r) V(r) \\
    &\pe  +\, (ω_nn)^{-\frac12} r^{4-\frac32n} U(r) \norm[\Lom2]{\tf}
          + ω_n^{-\f12} r^{3-n} U^\frac12(r) \norm[\Lom2]{\tg} \\
    &\le  - \frac14 [r^{2-n} U(r)]^2
          + 4(2n-2)^2 
          + 4 r^{4-2n} V^2(r) \\
    &\pe  +\, 4 (nω_n)^{-1} r^{4-n} \norm[\Lom2]{\tf}^2
          + 1
          + ω_n^{-1}r^{4-n} \norm[\Lom2]{\tg}^2,
  \end{align*}
  that is, with an obvious choice of $c_1>0$,
  \begin{align}\label{eq:r2u_est:r2_u_est_V}
    r^2 u(r) + r^{4-2n} U^2(r) \le c_1 + c_1 r^{4-n} \mc D(u, v) + c_1 r^{4-2n} V^2(r)
    \qquad \text{for all $r \in (0, R)$}.
  \end{align}
  We now combine \eqref{eq:r2u_est:r2_u_est_V} with Lemma~\ref{lm:V_est_M} for $ε=\f1{2c_1\max\{R, 1\}}$.
  For $n = 3$, this yields $c_2>0$ such that
  \begin{align}\label{eq:r-2U2-3D}
        r^{-2} U^2(r)
    \le c_1 + c_1 r \mc D(u, v) + c_1 r^{-2} V^2(r)
    \le c_2 + c_2 r \mc D(u, v) + \frac12 M^2
  \end{align}
  for all $r \in (0, R)$,
  and for $n \ge 4$, we instead obtain $c_2>0$ such that
  \begin{align}\label{eq:r-2U2-4D}
        r^{-n} U^2(r)
    =   r^{n-4} r^{4-2n} U^2(r)
    \le c_1 r^{n-4} + c_1 \mc D(u, v) + c_1 r^{-n} V^2(r)
    \le c_2 + c_2 \mc D(u, v) + \frac12 M^2
  \end{align}
  for all $r \in (0, R)$.
  Taking the supremum over $r \in (0, R)$ in \eqref{eq:r-2U2-3D} or \eqref{eq:r-2U2-4D} yields
  \begin{align*}
    M^2 \le
    \begin{cases}
      2c_2 + 2c_2 R \mc D(u, v), & n = 3, \\
      2c_2 + 2c_2 \mc D(u, v), & n \ge 4.
    \end{cases}
  \end{align*}
  Hence by Lemma~\ref{lm:V_est_M}, with some $c_3>0$,
  \begin{align*}
    r^{-n} V^2(r) \le c_3 + c_3 \mc D(u, v)
    \qquad \text{for all $r \in (0, R)$}.
  \end{align*}
  Plugging this back into \eqref{eq:r2u_est:r2_u_est_V} and making use of $c_1 \le c_1 R^{n-4} r^{4-n}$ for all $r \in (0, R)$ if $n \ge 4$ yields the desired estimate.
\end{proof}

\begin{lem}\label{lm:v_lnr_est}
Let $n\ge 3$, \eqref{ass:domain}, \eqref{ass:Sparameters}.
  There exists $C > 0$ such that for all $(\tu,\tv)\in \calS(m_u,m_v,B,γ)$,
  \begin{align*}
    v(r) \le C
    \begin{cases}
      |\ln r| + 1 + \mc D^\frac12(u, v),       & n = 3, \\
      1 + (|\ln r| + 1) (\mc D^\frac12(u, v)+1),  & n = 4, \\
      1 + r^{2-\frac n2} (\mc D^\frac12(u, v)+1), & n > 4, \\
    \end{cases}
  \end{align*}
  for all $r \in (0, R)$.
\end{lem}
\begin{proof}
  Assume first $n \ge 4$.
  As Lemma~\ref{lm:r2u_est} contains $M \le C (\mc D^\frac12(u, v)+1)$,
  the statement follows from Lemma~\ref{lm:v_lnr_est_M}.

For $n=3$, we leverage the additional factor $r$ and for $r\in(0,R)$ according to Lemma~\ref{lm:r2u_est} estimate $r^{-1}U(r) = \sqrt{r^{-2}U^2(r)}\le \sqrt{C}\sqrt{1+r\calD(\tu,\tv)}\le \sqrt{C}(1+\sqrt{r}\calD^{\f12}(\tu,\tv))$ in \eqref{eq:v_lnr_est_M_special} while again relying on the boundedness of $\int_r^R ρ^{-\f12}\drho$. 
\end{proof}  

In order to shorten notation, we introduce the following abbreviation (which will hide inessential additive constants).
\begin{df}
 For $(\tu,\tv)\in \calS_0$, we let
 \begin{equation*}
  \D\defs \D(\tu,\tv) \defs 1+\calD(\tu,\tv).
 \end{equation*}
\end{df}
With this notation, for easier reference, let us collect the following estimates from Lemma~\ref{lm:r2u_est} and Lemma~\ref{lm:v_lnr_est}.
\begin{corollary}\label{cor:estimate-collection}
Let $n=3$, \eqref{ass:domain}, \eqref{ass:Sparameters}, $κ\ge 1$. Then there are $k_1,k_2>0$ and for every $ε>0$ there is $k_3>0$ such that for $(\tu,\tv)\in \calS(m_u,m_v,B,γ)$ and each $r\in (0,R)$,
\begin{align}
 u^{κ-1}(r)&\le k_1r^{2-2κ}+k_1\D^{κ-1}r^{1-κ}\label{c1}\\
 U(r)&\le k_2r+k_2\D^{\f12}r^{\f32}\label{c2}\\
 v(r)&\le k_3\D^{\f12}r^{-ε}.\label{c3}
\end{align}
Let $n\ge4$, \eqref{ass:domain}, \eqref{ass:Sparameters}. Then there are $k_4,k_5>0$ and for every $ε>0$ there is $k_6>0$ such that for every $(\tu,\tv)\in \calS(m_u,m_v,B,γ)$,
\begin{align}
 u(r)&\le k_4 \D r^{2-n} \label{c6}\\
 U(r)&\le k_5 \D^{\f12} r^{\f n2} \label{c5}\\
 v(r)&\le k_6 \D^{\f12} r^{2-\f n2 - ε} \label{c4}
\end{align}
for all $r\in(0,R)$.
\end{corollary}
\begin{remark}
  We note that an estimate of the form $u(r) \le k \D r^{-\alpha}$ for some $\alpha < n$ implies $U(r) \le k \D \int_0^r \rho^{n-1-\alpha} \drho = \frac{k}{n-\alpha} \D r^{n-\alpha}$.
  That is, for $n = 4$ the estimate \eqref{c6} implies \eqref{c5} with $\D^\frac12$ replaced by $\D$.
  The smaller, hence more favourable, power of $\D$ in the estimates for $U$ than those for $u$
  implies that we prefer to estimate expressions involving $U$ over those with $u$ in the following section.
\end{remark}

\begin{remark}\label{rem:differences3d}
  Comparing the cases of $n=3$ and $n\ge 4$, two differences are notable: Some estimates are shorter in the higher-dimensional case, since the right-hand side has only one instead of two summands. Secondly, in the case of $n=3$, the estimate \eqref{c3} for $v$ is not obtained upon plugging in $n=3$ in \eqref{c4}; the estimate is comparatively weaker.
  As we shall see below, this problem can be circumvented by, after integrating by parts, relying on an estimate for $v_r$ and Lemma~\ref{lm:vr_U_F_V} instead.
\end{remark}

\section{Controlling \tops{$\intom u^\kappa v$}{the integral of u kappa v}}\label{sec:ioukappav}
As indicated by Remark~\ref{rem:differences3d}, it makes sense to split the treatment of $\intom u^{κ}v$ in the cases of $n=3$ (Lemma~\ref{lem:estioukappav3}) and $n\ge 4$ (Lemma~\ref{lem:estioukappav4}).

\begin{lem}\label{lem:estioukappav3}
  Let $n = 3$ and $\kappa \in [1, \frac32)$. Assume \eqref{ass:domain}, \eqref{ass:Sparameters}, $γ<\f{5}2-κ$.
  Then there are $ε\in(0,1)$ and $C>0$ such that for all $(\tu,\tv)\in\calS(m_u,m_v,B,γ)$, $\intom \tu^\kappa \tv \le C \D^{1-\eps}(\tu, \tv)$.
\end{lem}
\begin{proof}
  We choose $ε\in (\max\{γ-1,0\},\f32-κ)$, which results in $2-2κ-ε>-1$, $\frac52-2κ-3ε>-1$, $ε<\frac32-κ<2-κ$, $\frac52-2κ-2ε>-1$ and $3-2κ-3ε>-1$.
  During this proof, we use the constants from Corollary~\ref{cor:estimate-collection}.
  Since $U_r = r^{2} u \ge 0$, \eqref{c1} implies
  \begin{align*}
          \int_0^R r^2 u^\kappa v \dr
    &=    \int_0^R u^{\kappa-1} U_r v \dr \\
    &\le  k_1 \int_0^R \Big(r^{2-2\kappa} + \D^{\kappa-1} r^{1-\kappa}\Big) U_r v \dr \\
    &\le   k_1 \int_0^R r^{1-2\kappa} U v \dr
          + k_1 \D^{\kappa-1} \int_0^R r^{-\kappa} U v \dr \\
    &\pe  -\, k_1 \int_0^R r^{2-2\kappa} U v_r \dr
          - k_1 \D^{\kappa-1} \int_0^R r^{1-\kappa} U v_r \dr \\
    &\pe  +\, c_a \D^{\kappa-1} \\
    &\sfed I_1 + \dots + I_5,
  \end{align*}
  where we have integrated by parts, used that $(2κ-2)k_1\le k_1$ and $(κ-1)k_1\le k_1$ and written $c_a=k_1\f{m_u}{ω_3}BR^{-γ}(R^{2-2κ}+R^{1-κ})$.
  We further note that
  $|F| \le \D^\frac12 r^\frac32$ by Hölder's inequality and hence \eqref{c2} and Lemma~\ref{lm:vr_U_F_V} show that
  \begin{equation}\label{est-vr}
  -v_r \le r^{-2} (U + |F|) \le k_2 r^{-1} + c_b \D^\frac12 r^{-\frac12},
  \end{equation}
  with $c_b=k_2+1$.
  Moreover, we can by \eqref{def:SmmBg} or \eqref{c3} estimate
  \begin{equation}\label{est:1+v}
   1+v \le c_c r^{-1-\eps}, \qquad \text{or} \qquad 1+v \le c_d \D^\frac12 r^{-\eps},
  \end{equation}
where $c_c=R^{1+ε}+BR^{1+ε-γ}$ and $c_d=R^{ε}+k_3$.

We then introduce $C>0$ as -- see computations below -- a suitable sum of products of $k_1$, $k_2$, $c_a$, $c_b$, $c_c$, $c_d$, $\frac{m_u}{ω_3}\ge U(R)$ and the integrals $\int_0^R r^{s} \dr$ for $s\in \{2-2\kappa - \eps,\allowbreak\frac52-2\kappa - 3\eps,\allowbreak1-\kappa-\eps,\allowbreak\frac32-\kappa-1-\eps,\allowbreak\frac52 -2\eps-2\kappa,\allowbreak3-3\eps-2\kappa,\allowbreak\frac12-\kappa\}$,
 noting its finiteness due to the conditions on $ε$ and $κ$.
  Thus,
  \begin{align*}
          I_1
    \le   \widetilde{I_1}
    &\defs k_1 \int_0^R r^{1-2\kappa} U (v+1) \dr \\
    &\le  k_1k_2 \int_0^R r^{2-2\kappa} (v+1) \dr
          + k_1k_2 \D^\frac12 \int_0^R r^{\frac52-2\kappa} (v+1)^{1-2\eps} (v+1)^{2\eps} \dr \\
    &\le  k_1k_2c_d \D^\frac12 \int_0^R r^{2-2\kappa-\eps} \dr
          + k_1k_2c_c^{2ε}c_d^{1-2ε} \D^{1-\eps} \int_0^R r^{\frac52-2\kappa - 3\eps} \dr
    \le   C \D^{1-\eps},
  \end{align*}
  by successive applications of \eqref{c2} and (both parts of) \eqref{est:1+v};
  \begin{align*}
          I_2
    \le   \widetilde{I_2}
    &\defs  k_1 \D^{\kappa-1} \int_0^R r^{-\kappa} U (v+1) \dr \\
    &\le  k_1k_2 \D^{\kappa-1} \int_0^R r^{1-\kappa} (v+1) \dr
          + k_1k_2 \D^{\kappa-\frac12} \int_0^R r^{\frac32-\kappa} (v+1) \dr \\
    &\le  k_1k_2c_d \D^{\kappa-\frac12} \int_0^R r^{1-\kappa-\eps} \dr
          + k_1k_2c_c \D^{\kappa-\frac12} \int_0^R r^{\frac32-\kappa-1-\eps} \dr
     \le  C \D^{\kappa-\frac12}
  \end{align*}
  due to \eqref{c2} and \eqref{est:1+v}, and
  \begin{align*}
          I_3
    &\le  k_1k_2 \int_0^R r^{1-2\kappa} U \dr
          +  k_1c_b \D^\frac12 \int_0^R r^{\frac32-2\kappa} U^{1-2\eps} U^{2\eps} \dr \\
    &\le  k_2 \widetilde{I_1}
          + k_1k_2^{1-2\eps}c_b \D^\frac12 U^{2\eps}(R) \int_0^R r^{\frac52 -2\eps-2\kappa} \dr
          + k_1k_2^{1-2\eps}c_b \D^{1-\eps} U^{2\eps}(R) \int_0^R r^{3-3\eps-2\kappa} \dr
     \le  C \D^{1-\eps}
  \end{align*}
  by \eqref{est-vr}, \eqref{c2} and \eqref{esti;UV}, and
  \begin{align*}
          I_4
    &\le  k_1k_2 \D^{\kappa-1} \int_0^R r^{-\kappa} U \dr
          + k_1c_b \D^{\kappa-\frac12} \int_0^R r^{\frac12-\kappa} U \dr \\
    &\le  k_2 \widetilde{I_2}
          + k_1c_b \D^{\kappa-\frac12} U(R) \int_0^R r^{\frac12-\kappa} \dr
     \le  C \D^{\kappa-\frac12},
  \end{align*}
  due to \eqref{est-vr} and \eqref{esti;UV}.
  Since $\D \ge 1$, $κ-1 \le 1-ε$ and $κ-\f12 \le 1-ε$, adding these estimates (and $I_5 = c_a \D^{κ-1}$) and recalling $\intom \tu^\kappa \tv = ω_3 \int_0^R r^2 u^\kappa v \dr$ yields the claim.
\end{proof}

\begin{remark}
  The assumption $\kappa \in [1, \frac32)$ in Lemma~\ref{lem:estioukappav3} is optimal for a proof based on the estimates in Corollary~\ref{cor:estimate-collection};
  that is, the latter cannot be combined in a more clever way to enlarge the range of admissible $\kappa$.
  Indeed, even the stronger assumptions $u(r) \le c_1 r^{-2}$, $v(r) \le c_2$ only imply
  $\intom u^{\kappa} v \le c_1^{\kappa} c_2 \omega_3 \int_0^R r^{2-2\kappa} \dr$, which is finite only for $\kappa < \frac32$.
\end{remark}

If we are interested in the case $κ=1$ only, which is the one relevant for the classical Keller--Segel system, the proof becomes even much shorter (and additionally no longer requires the condition $γ<\f32$ of Lemma~\ref{lem:estioukappav3}). We state it as Lemma~\ref{lem:shortproof-for-3d}.
In fact, for $n=3$, this lemma can replace \cite[Section~4]{win_bu_higherdim}. In particular, the clever split of the domain in an inner and outer part for separate estimates, as pursued in \cite{win_bu_higherdim}, now seems unnecessary.

\begin{lem}\label{lem:shortproof-for-3d}
 Let $n = 3$. Assume \eqref{ass:domain}, \eqref{ass:Sparameters}.
 Then there are $ε>0$ and $C>0$ such that for all $(\tu,\tv)\in\calS(m_u,m_v,B,γ)$, $\intom \tu \tv \le C \D^{1-\eps}(\tu, \tv)$.
\end{lem}
\begin{proof}
We let $ε\in(0,\f12)$ and $η\in(0,1-2ε)$. Then \eqref{c2} shows that $U(r)\le k_2(1+\D^{\frac{1}{2}}r^{\frac 12})r \le k_2(1+R^{\frac 12})\D^{\frac 12} r$ for all $r\in(0,R)$, and additionally relying on \eqref{esti;UV} and \eqref{c3} (with $\eps = \eta$), by an integration by parts we have
\begin{align*}
 \int_0^R r^2 uv \dr &= \int_0^R U_r v \dr
 \le k_3 \D^{\frac 12} \int_0^R U_r r^{-\eta} \dr = k_3 \eta \D^{\frac 12} \int_0^R U^{2ε}U^{1-2ε}r^{-\eta-1} \dr + k_3\D^{\frac 12} U(R)R^{-\eta}
\\
 &\le k_2^{1-2\ep} k_3 \eta (1+R^{\frac 12})^{1-2\ep}\kl{\f{m_u}{ω_3}}^{2\ep} \D^{1-\ep}\int_0^R r^{-\eta-2\ep} \dr + k_3 \D^{\frac 12}\f{m_u}{ω_3} R^{-\eta}\le \f{C}{\omega_3}\D^{1-\ep},
\end{align*}
with an obvious choice of $C>0$.
\end{proof}

For $n \ge 4$, the following proof contains the key point for the condition the theorems pose on $κ$.

\begin{lem}\label{lem:estioukappav4}
  Let $n \ge 4$ and $\kappa \in [1, \frac{n}{n-1})$.
 Assume \eqref{ass:domain}, \eqref{ass:Sparameters}.
  Then there are $ε>0$ and $C>0$ such that for all $(\tu,\tv)\in\calS(m_u,m_v,B,γ)$,
  $\intom \tu^\kappa \tv \le C \D^{1-\eps}(\tu,\tv)$.
\end{lem}
\begin{proof}
The condition
$\kappa \in [1, \frac{n}{n-1})$ implies that
\begin{align*}
-(\kappa-1)(n-2) + 1 - \frac n2 + (3-2\kappa) \frac n2 &
= -2(n-1)\kappa + 2n-1 \\
&> -2n + 2n -1 = -1.
\end{align*}
Relying on this, we pick $ε\in(0,\f 32-κ)$ such that $-(\kappa-1)(n-2) + 1 - \frac n2 + (3-2\kappa-2ε) \frac n2 -ε> -1$
and abbreviate $a \defs -(\kappa-1)(n-2) + 2 - \frac n2 - ε$.
As $n \ge 4$, $κ \ge 1$ and $ε > 0$, we have $a < 0$;
moreover, $a + n > 0$ because of $(κ-1)(n-2) < \f{n-2}{n-1} < 1$ and $ε < \f32$, so that $r^a U(r) \le \f{\|u\|_{L^\infty(\Omega)}}{n} r^{a+n} \to 0$ as $r \searrow 0$.

Again with the constants taken from Corollary~\ref{cor:estimate-collection}, we use \eqref{c4}, \eqref{c5}, \eqref{c6}, integrate by parts and use that $U$ is nondecreasing to estimate
  \begin{align*}
          \int_0^R r^{n-1} u^\kappa v \dr
    &=    \int_0^R u^{\kappa-1} U_r v \dr
     \le  k_6k_4^{κ-1} \D^{\kappa-\frac12} \int_0^R r^{a} U_r \dr \\
    &=    c_a \D^{\kappa-\frac12} \int_0^R r^{a-1} U^{3-2\kappa-2ε} U^{2\kappa-2+2ε} \dr
          + c_b U(R) \D^{\kappa-\frac12} \\
    &\le  c_a k_5^{3-2κ-2ε} U^{2\kappa-2+2ε}(R) \D^{1-ε} \int_0^R r^{-(\kappa-1)(n-2) + 1 - \frac n2 + (3-2\kappa-2ε)\frac n2-ε} \dr
          + c_b U(R) \D^{1-ε}
  \end{align*}
with $c_a \defs k_6k_4^{κ-1}|a|$ and $c_b \defs k_6k_4^{κ-1}R^{a}$,
where in the last step we have also used $\D \ge 1$ and $κ - \f12 \le 1-ε$.
With a view towards \eqref{esti;UV} estimating $U(R)\le \f{m_u}{ω_n}$ and noting finiteness of the integral, we conclude the claimed inequality.
\end{proof}

\section{The crucial relation between \tops{$\calF$}{F} and \tops{$\calD$}{D} in \tops{$n=2$}{n=2}}\label{sec:2d}
As indicated in Remark~\ref{rem:nonsingularin2d}, we separately deal with the case of $n=2$. Also in this case, the blow-up proof crucially relies on the relation between $\calF$ and $\calD$ (to be stated later in Lemma~\ref{lem:DgeqF}), which stems from estimates like those exhibited in Section~\ref{sec:ioukappav} (for $κ=1$) in the case of $n\ge 3$.

For the two-dimensional case, this estimate goes back to the work of Mizoguchi and Winkler \cite{mizowin} and is derived via a delicate splitting of the domain of integration into different (interior, intermediate, exterior) parts.

 The choice of one border, in particular, is heavily reliant on the total mass in one part of the domain. This might suggest that the whole construction could be susceptible to the precise mass of solutions, which, in the classical Keller--Segel system, is conserved -- and, in fact, the estimates in \cite{mizowin} are stated for functions of a precise total mass only.

Such conservation of mass no longer is present if logistic type terms are incorporated in the system. We could now follow the proofs of \cite{mizowin} and ensure that boundedness of the total mass -- as given in this setting -- is still sufficient for the estimates to hold.

However, it even turns out that the reasoning of \cite{mizowin} can be refined and it is not necessary to deal with an inner part of the domain containing total mass of exactly $8π$. This serves to shorten the proof significantly.

The main resource for this improvement lies in Lemma~\ref{lem;inner;full}, where estimates arising from the Trudinger--Moser inequality are applied to the product of $u$ with a suitable characteristic function (instead of to $u$).

Firstly, however, we continue the study of the $2$-dimensional case from the following corollary of Lemma~\ref{lem:r2u}.

\begin{lem}\label{lem:2dcase:r2u}
 Let $n=2$, \eqref{ass:domain}, \eqref{ass:Sparameters}, $γ\le1$. Then for all $(\tu,\tv)\in\calS(m_u,m_v,B,γ)$,
 \begin{equation}\label{eq:r2u-2d}
          r^{2} u(r)
    \le  - \frac12 [U(r)]^2
          + 2  U(r)
      + \f{1}{2π} ( m_u+1) ( BR^{1-γ}+  \|\tf\|_{\Lom2} +\|\tg\|_{\Lom2})\, r
 \end{equation}
  for every $r\in(0,R)$.
\end{lem}
\begin{proof}
 Upon inserting $n=2$, \eqref{eq:r2u} reads
  \begin{equation*}
          r^{2} u(r)
    \le  - \frac12 [U(r)]^2
          + 2  U(r)
      +\, U(r) V(r)
          + \f1{2\sqrt{π}} r U(r) \|\tf\|_{\Lom2}
          + \f1{\sqrt{2π}} r U^\frac12(r) \|\tg\|_{\Lom2}.
 \end{equation*}
 We use that by \eqref{esti;UV}, $U(r)\le \f{m_u}{2π}$, hence $\f{U(r)}{2\sqrt{π}}\le \f{m_u}{2π}$ and $\f{U^{\f12}(r)}{\sqrt{2π}}\le \f{\sqrt{m_u}}{2π}\le \f{m_u+1}{2π}$ and that $V(r)=\int_0^r ρ v(ρ) \drho \le B \int_0^r ρ^{1-γ} \drho\le BR^{1-γ} r$, since $γ\le 1$, obtaining \eqref{eq:r2u-2d}.
\end{proof}

\begin{corollary}\label{cor;esti;ru(r)}
Let $n=2$, \eqref{ass:domain}, \eqref{ass:Sparameters}, $γ\le 1$.
  Let $(u,v)\in \calS(m_u,m_v,B,γ)$ and suppose that $U(r_0) = 4$ for some $r_0 \in (0,R)$. Then
  \begin{align}\label{ineq;ru(r)}
    r u(r) \le \frac{1}{2\pi} (1+ m_u) (\lp{2}{\tf} + \lp{2}{\tg} + BR^{1-γ}) \qquad
    \mbox{for all}\ r\in (r_0,R).
  \end{align}
\end{corollary}
\begin{proof}
By monotonicity of $U$ we know that $U(r) \ge 4$ for all $r\in (r_0,R)$ and hence $2U(r) - \frac 12 U^2(r)\le 0$ for any such $r$. Therefore, \eqref{eq:r2u-2d} implies \eqref{ineq;ru(r)}.
\end{proof}

With this, we have the essential estimate for dealing with integrals over the outer part of the domain; we now turn our attention to the inner part.

We start with the following corollary of the Trudinger--Moser inequality, in the form given by \cite[p.~414]{NSY}:
\begin{lem}\label{lem:TMIasinNSY}
 There is $\kTMI>0$ such that for every bounded domain $\Omega\subset ℝ^2$ and every $v\in W_0^{1,2}(\Om)$,
 \[
  \io \exp |v| \le \kTMI |\Om| \exp\kl{\f1{16\pi} \norm[\Lom2]{\nabla v}^2}.
 \]
\end{lem}

Another essential
ingredient of the treatment of the integral of $uv$ in the inner part of the domain is the following variant of Jensen's inequality.

\begin{lem}\label{lem:jensen}
 Let $\Om\subset ℝ^n$ be measurable, $z\colon \Om\to [0,\infty)$ be a measurable function with $\io z>0$ and let $σ \in \Lom1\setminus\set{0}$ be nonnegative. Then
 \[
  \io \kl{\ln z(x)} σ (x)\dx \le \norm[\Lom1]{σ}\ln \kl{\f1{\norm[\Lom1]{σ}}\io z(x)σ(x)\dx}.
 \]
\end{lem}
\begin{proof}
 Jensen's inequality is applied to the probability measure $\f{σ(x)}{\norm[\Lom1]{σ}}\dx$ and the convex function $-\ln$ (or possibly for a convex extension of $-\ln$ from some interval $[ε,\infty)$ to $ℝ$, together with an approximation of $z$ by $z+ε$).
\end{proof}

That we want to apply the following to the choice of $φ$ being the product of $u$ with a characteristic function (and not just $φ=u$) makes it important to only require nonnegativity of $φ$ and not positivity.

\begin{lem}\label{lem:TMIcor}
 Let $\Om\subset ℝ^2$ be a bounded domain.
 For every nonnegative $\varphi\in \Lom1$ such that $\io \varphi\ln \varphi<\infty$ and every $\psi\in W_0^{1,2}(\Om)$,
 \[
  \io \varphi\psi\le \io \varphi\ln \varphi + \f{m}{16\pi}\io |\nabla \psi|^2 + m\ln \kl{\kTMI |\Om|} + \f1\ure,
 \]
 where $m=\io \varphi$.
\end{lem}
\begin{proof}
 If $m=0$, then $φ=0$ a.e.\ and the claim is trivial, so that we may assume $m>0$.
 Owing to the estimate
 \[
  φ\ln φ\le φ\ln (φ+ε)\le φ \ln (2\max\set{φ,1}) \le φ (\ln 2 + \ln\max\set{φ,1}) = φ\ln 2+ (φ\ln φ)_+
 \]
 for all $ε\in(0,1)$,
 we may rely on Lebesgue's dominated convergence theorem and from Lemma~\ref{lem:jensen}  conclude that
 \begin{align*}
  \io \varphi\psi-\io \varphi\ln \varphi &=
  \lim_{ε\downto 0}\kl{\io \varphi\psi-\io \varphi\ln (\varphi+ε)} =
   \lim_{ε\downto 0} \kl{\io \kl{\ln \f{\ure^{\psi}}{\varphi+ε}} \varphi}\\
   &\le  \lim_{ε\downto 0} m\ln\kl{\f1m \io \f{\ure^{\psi}}{\varphi+ε} \varphi}\le
  m\ln\kl{\f1m \io \ure^{\psi}},
 \end{align*}
 whereupon an application of Lemma~\ref{lem:TMIasinNSY} shows
  \begin{align*}
  \io \varphi\psi-\io \varphi\ln \varphi &\le m\ln\kl{\f1m \io \ure^{\psi}} \le m\ln\kl{\f1m \kTMI |\Om| \exp\kl{\f1{16\pi} \norm[\Lom2]{\nabla \psi}^2}}\\
  &=m\ln\f{\kTMI |\Om|}{m} + \f{m}{16\pi}\io |\nabla \psi|^2
 \end{align*}
 and the claim follows from $m\ln m\ge -\f1\ure$.
\end{proof}
The application to the integral $\int_{\Om_0} uv$ over just an interior part $\Om_0$ of the domain takes place in Lemma~\ref{lem;inner;full}. Here, $\Om_0$ is chosen such that $\io|∇v|^2$ does not contribute more to the right-hand side of the inequality than the corresponding term in $\calF(u,v)$ can absorb.
\begin{lem}\label{lem;inner;full}
Let $B,γ>0$.
 Let $\tv\in W^{1,2}(\Om)$ be radially symmetric and such that $v(r)\le Br^{-\gamma}$ for each $r\in(0,R)$. Let $\tu\in \Lom1$ be nonnegative and such that $\io \tu\ln \tu<\infty$. Moreover, let $\Om_0\subset \Om$ be open and such that $\int_{\Om_0}\tu\le 8\pi$. Then, with $\kTMI$ from Lemma~\ref{lem:TMIasinNSY},
 \[
   \int_{\Om_0} \tu\tv \le \int_{\Om_0} \tu\ln \tu + \f12 \io |\nabla \tv|^2 + 8\pi\big(\ln\kl{\kTMI|\Om|}\big)_+ + \f1\ure + 8\pi BR^{-\gamma}.
 \]
\end{lem}
\begin{proof}
 We observe that $\psi\defeq \tv-v(R)$ belongs to $W_0^{1,2}(\Om)$ and hence with $\varphi\defeq \tu\mathds 1_{\Om_0}$ and $m\defeq \int_{\Om_0}\tu\le 8\pi$, Lemma~\ref{lem:TMIcor} guarantees
 \begin{align*}
 \io \tu\mathds 1_{\Om_0} (\tv-v(R))
 &\le \int_{\Om_0} \tu\ln \tu + \f{m}{16\pi}\io |\nabla \tv|^2 + m\ln \kl{\kTMI|\Om|} + \f1\ure\\
 &\le \int_{\Om_0} \tu\ln \tu + \f12\io |\nabla \tv|^2 + 8\pi\big(\ln \kl{\kTMI|\Om|}\big)_+ + \f1\ure
 \end{align*}
 and hence, as $v(R)\le BR^{-γ}$,
 \begin{align*}
  \int_{\Om_0} \tu\tv
  &=\io \tu\mathds 1_{\Om_0} (\tv-v(R)) + v(R)\int_{\Om_0}\tu\\
  &\le \int_{\Om_0} \tu\ln \tu + \f12\io |\nabla \tv|^2 + 8\pi\big(\ln\kl{\kTMI|\Om|}\big)_+ + \f1\ure + 8\pi BR^{-\gamma}.
  \qedhere
 \end{align*}
\end{proof}
If we combine the estimates for $\int uv$ over the inner (Lemma~\ref{lem;inner;full}) and outer (Corollary~\ref{cor;esti;ru(r)}) parts of the domain, we achieve the following relation between $\calF$ and $\calD$.
\begin{lem}\label{lem:newFbyD}
 Let $n=2$, \eqref{ass:domain}, \eqref{ass:Sparameters}, $γ\in(0,1)$.
 There is $C>0$ such that for every $(\tu,\tv)\in \calS(m_u,m_v,B,γ)$,
 \begin{equation}\label{esti:FbyD}
  -\calF(\tu,\tv)\le C(\calD(\tu,\tv)+1)^{\f12}.
 \end{equation}
\end{lem}
\begin{proof}
From Corollary~\ref{cor;esti;ru(r)}, we know that there is $c_1>0$ such that if $(\tu,\tv)\in \calS(m_u,m_v,B,γ)$ and $r_0 \in (0,R)$ is chosen such that $U(r_0)=4$, then
  \begin{align*}
    r u(r) &\le \frac{1}{2\pi} (1+ m_u) (\lp{2}{\tf} + \lp{2}{\tg} + BR^{1-γ})\\
    &\le c_1(\calD+1)^{\f12}
    \qquad \mbox{for all}\ r\in (r_0,R)
  \end{align*}
  and consequently, for $c_2=\frac{2π}{1-\gamma} c_1BR^{1-γ}$,
  \begin{align}\label{outer;esti}
        \int_{\Omega \setminus B_{r_0}} \tu\tv
  &=    2\pi \int_{r_0}^R r u v \dr
   \le  2\pi c_1 \big( \mc D(\tu,\tv) + 1 \big)^\frac12 B \int_{0}^R r^{-γ}\dr
   \le  c_2 \big( \mc D(\tu, \tv) + 1 \big)^\frac12.
\end{align}
Put $r_0\defs \sup\{r\in (0,R); U(r) < 4\}$.
If $r_0 =R$ (which means that $U(R) = U(r_0) \le 4$) then Lemma~\ref{lem;inner;full} (with $\Om_0=\Om$) directly tells us that
\[
  -\mc F(\tu,\tv) = \io \tu\tv - \io \tu\ln \tu - \frac 12\io |\nabla \tv|^2 - \frac 12 \io \tv^2 \le
   8\pi\big(\ln\kl{\kTMI|\Om|}\big)_+ + \f1\ure + 8\pi BR^{-\gamma},
\]
and if $r_0 < R$ (which means that $U(r_0) =4$) then we derive from combination of Lemma~\ref{lem;inner;full} with \eqref{outer;esti} that
\begin{align*}
  -\mc F(\tu,\tv)
  &= \int_{B_{r_0}} \tu\tv - \int_{B_{r_0}} \tu\ln \tu - \frac 12\io |\nabla \tv|^2
     + \int_{\Omega\setminus B_{r_0}} \tu\tv - \int_{\Omega\setminus B_{r_0}} \tu\ln \tu - \frac 12 \io \tv^2
\\
  &\le  8\pi\big(\ln\kl{\kTMI|\Om|}\big)_+ + \f1\ure + 8\pi BR^{-\gamma} + c_2 \big( \mc D(\tu, \tv) + 1 \big)^\frac12 + \frac{|\Omega|}{\ure}.
\end{align*}
This means \eqref{esti:FbyD}.
\end{proof}

\section{Differential inequality and blow-up}\label{sec:DI-and-BU}

The keystone of the blow-up proof lies in a differential inequality, as discussed in the introduction. The basic form of the underlying quasi-energy identity, which differs from the source-free Keller--Segel system by its nontrivial right-hand side, is given by this lemma:

\begin{lem}\label{lem;Lyapunov1}
Let $n\ge 1$, $\Omega\subset\R^n$ be a bounded smooth domain, $λ,μ\in C^0(\Ombar)$, $κ\ge 1$, and for some $T\in (0,\infty]$ let $(\tu,\tv)\in C^{2,1}(\Ombar\times(0,T))\cap C^0(\Ombar\times[0,T))$ be a solution of \eqref{prob} in $\Ombar\times[0,T)$. Then we have
\begin{align}
  &\ddt\mathcal{F}(\tu(\cdot,t),\tv(\cdot,t)) + \mathcal{D} (\tu(\cdot,t),\tv(\cdot,t)) \nn \\
  &\quad= \bigg[-  \intom \lambda \tu \tv
      +  \intom \lambda \tu \ln \tu
      +  \intom \mu \tu^\kappa \tv
      -  \intom \mu \tu^\kappa \ln \tu
      + \io λu - \io μu^{κ}
      \bigg](\cdot,t), \label{energyderivative}
\end{align}
where $\calF$ and $\calD$ are from \eqref{energy-functional} and \eqref{def:D}, respectively.
\end{lem}
\begin{proof}
 Explicit computation (cf.\ \eqref{energyidentity} for the result with $\lambda=\mu=0$).
\end{proof}

Before discussing the right-hand side, let us summarize the findings of the preceding sections insofar as they relate to the left-hand side of \eqref{energyderivative}.
The crucial observation -- going back to \cite{win_bu_higherdim} and \cite{mizowin} -- that allows one to use the dissipative terms, namely, is the following.

\begin{lem}\label{lem:DgeqF}
Let $n\ge 2$, \eqref{ass:domain}. There is $ε\in(0,1)$ such that the following holds:
 Let \eqref{ass:Sparameters}
 (and $γ<1$ if $n=2$). Then there is $C>0$ such that for all $(u,v)\in \calS(m_u,m_v,B,γ)$,
 \begin{equation}\label{eq:DgeqF}
 \calD(\tu,\tv)\ge C(-\calF(\tu,\tv))_{+}^{\f{1}{1-ε}}-1.
 \end{equation}
\end{lem}
\begin{proof}
 The two-dimensional case (with $ε=\f12$) is shown in Lemma~\ref{lem:newFbyD}; for $n= 3$ and $n\ge 4$ we apply Lemma~\ref{lem:shortproof-for-3d}
 or Lemma~\ref{lem:estioukappav4} with $κ=1$, respectively,
 in all cases achieving 
 \begin{equation*}
   -\calF(\tu,\tv)\le \intom uv - \intom u \ln u \le \intom uv + \frac{|\Omega|}{\ure} \le \f{1}{C^{1-ε}} \D^{1-ε}
 \end{equation*}
 with suitable $C>0$.
\end{proof}

At this point, it becomes important that solutions of \eqref{prob} remain in $\mathcal S(m_u,m_v,B,γ)$ for some $m_u,m_v,B,γ$, that is, in particular, that they obey certain pointwise estimates, so that Lemma~\ref{lem:DgeqF} (i.e., the estimates of Sections~\ref{sec:pointwise-estimates}, \ref{sec:ioukappav}, \ref{sec:2d}) can be applied. This will be stated in Lemma~\ref{lem:solutionsremaininS}.
Also for treating the strongest remaining term on the right of \eqref{energyderivative}, pointwise estimates for solutions will be essential.
In order to ascertain these estimates, in the following lemma we collect corresponding bounds, which are already known from the literature.

\begin{lem}\label{lem:bounds}
Assume $n\ge2$, \eqref{ass:domain}, $λ,μ\in C^0(\Ombar)$, $μ\ge 0$. Let $T^*\in(0,\infty)$, $K>0$.
\begin{enumerate}[(i)]
\item\label{lem:bounds:i} Then there is $C>0$ such that for every $(u_0, v_0)$ fulfilling \eqref{eq:init_data}
with $\io u_0\le K$ and $\io v_0\le K$, for any $T\in(0,T^*]$ every corresponding solution $(\tu,\tv)$ of \eqref{prob} in $\Ombar\times[0,T)$
is radially symmetric with $\tu > 0$ and $\tv \ge 0$ in $\Ombar \times (0, T)$ and
\[
 \io \tu(\cdot,t)\le C,\quad \io \tv(\cdot,t)\le C \qquad \text{hold for all } t\in(0,T).
\]
\item\label{lem:bounds:ii} For every $γ\in(n-2,n-1)$ there is $C>0$ such that for every $u_0, v_0$ as in \eqref{eq:init_data} satisfying $\io u_0\le K$ and $\norm[W^{1,\frac{n}{γ+1}}(\Omega)]{v_0}\le K$, for any $T\in(0,T^*]$ every corresponding solution $(\tu,\tv)$ of \eqref{prob} in $\Ombar\times[0,T)$ satisfies
\[
 v(r,t)\le C r^{-γ} \qquad \text{for all } t\in(0,T), r\in(0,R).
\]
\item\label{lem:bounds:iii} For every $η \in (0, 1)$ there is $C>0$ such that for every $(u_0, v_0)$ as in \eqref{eq:init_data} with $\io u_0\le K$ and
  \begin{equation}\label{cond:v-forprofileu}
  r^{n(n-1)+η}u_0(r)\le K \text{ for all $r\in (0,R)$, and } \norm[W^{1,\infty}(\Om)]{|\cdot|^{n-1+\frac{η}{3n}}v_0} \le K,
  \end{equation}
  we have $\norm[W^{1,\f{n}{n-1+η}}(\Om)]{v_0}\le C$, and
  for any $T\in(0,T^*]$ every corresponding solution $(\tu,\tv)$ of \eqref{prob} in $\Ombar\times[0,T)$ satisfies
 \[
  u(r,t)\le Cr^{-n(n-1)-η} \qquad \text{for all } r\in(0,R), t\in(0,T).
 \]
\end{enumerate}
\end{lem}
\begin{proof}
  For statement (i), we first note that positivity and nonnegativity follow from the (strict) maximum principle. Hence $\ddt \io \tu \le \norm[\Lom\infty]{λ}\io \tu$ and for $\tv$ we subsequently integrate its equation over $\Om$.\\
 A proof of (ii), based on the consequence
 \[
  \norm[\Lom q]{∇\tv(\cdot,t)}\le C(q) \left( \norm[W^{1,q}(\Om)]{v_0}+\sup_{τ\in (0,t)} \norm[\Lom1]{\tu(\cdot,τ)} \right)
 \]
 of semigroup estimates (with $q=\f{n}{γ+1}$) is given in \cite[Lemma~3.2]{win_bu_higherdim}.

 As to (iii), let $η'\defs\f{η}{3n}$, $β\defs n-1+2η'$ and $p\in(\f n{β},\f n{n-1+η'})\subset(1,\f n{n-1})$.
 Since $v_0$ is bounded (with a bound that does not enter below) and $n-1+η'>0$, the function $|\cdot|^{n-1+η'}v_0$ vanishes at $0$; as its Lipschitz constant is at most $K$, we obtain $r^{n-1+η'}v_0(r)\le Kr$ and hence $v_0(r)\le Kr^{-(n-2+η')}$ and $|v_{0r}(r)|\le (n+η')Kr^{-(n-1+η')}$ for all $r\in(0,R)$, whenever $v_0$ is as in (iii).
 Due to $p(n-1+η')<n$ and $|\cdot|^{β}v_0=|\cdot|^{η'}\cdot|\cdot|^{n-1+η'}v_0$, this implies that there is $c>0$ such that $\norm[W^{1,p}(\Om)]{v_0}+\norm[W^{1,\infty}(\Om)]{|\cdot|^{β}v_0}\le cK$ for all such $v_0$.
 As $\f n{n-1+η}<\f n{β}<p$, Hölder's inequality turns this into the asserted bound for $\norm[W^{1,\f{n}{n-1+η}}(\Om)]{v_0}$.
 Since $\hat{u}(x,t) \defs  \tu(x,t) \ure^{-\lp{\infty}{\lambda} t}$, $x\in \Omega$ and $t\in(0,T)$, satisfies
\[
  \hat{u}_t - \Delta \hat{u} + \nabla \cdot (\hat{u}\nabla v) = (λ - \lp{\infty}{λ})\hat{u} - \mu \hat{u} \tu^{\kappa-1}
  \le 0
  \qquad \text{in $\Omega \times (0, T)$},
\]
  an application of \cite[Theorem~A.2 and Lemma~A.8]{CaoFuestFinitetimeBlowupFully2025} with $m=q=1$, $β$ and $p$ as above and $α\defs n(n-1)+η>nβ$ yields
  the desired pointwise estimate
  (cf.\ also the precedent \cite{WinklerBlowupProfilesLife2020} which requires stronger assumptions on $v_0$).
\end{proof}

In terms of the sets $\calS(m_u,m_v,B,γ)$, for which the crucial estimates in other sections were formulated, parts~(\ref{lem:bounds:i}) and~(\ref{lem:bounds:ii}) of Lemma~\ref{lem:bounds} read as follows.
\begin{lem}\label{lem:solutionsremaininS}
Assume $n\ge2$, \eqref{ass:domain}, $λ,μ\in C^0(\Ombar)$, $μ\ge 0$. Let $T^*\in(0,\infty)$, $K>0$.\\
 For every $γ\in(n-2,n-1)$, there are $m_u,m_v,B>0$ (depending on $λ,μ,T^*,K$) such that every solution $(\tu,\tv)$ of \eqref{prob} in $\Ombar\times[0,T)$ for any $T\in(0,T^*]$ emanating from initial data $(u_0,v_0)$ fulfilling \eqref{eq:init_data} and
 $\io u_0\le K$ and $\norm[W^{1,\f{n}{γ+1}}(\Om)]{v_0} \le K$
 satisfies
 \[
  (\tu(\cdot,t),\tv(\cdot,t))\in \calS(m_u,m_v,B,γ) \qquad \text{for all } t\in(0,T).
 \]
\end{lem}
\begin{proof}
 Lemma~\ref{lem:bounds}.
\end{proof}

\begin{remark}
 If $\inf \mu>0$ and $\kappa > 1$, through $\ddt \io \tu\le \norm[\Lom \infty]{λ} \io \tu - \inf \mu \io \tu^{κ}\le \norm[\Lom \infty]{λ} \io \tu - \inf \mu |\Omega|^{1-κ} \left(\io \tu\right)^{κ}$, the bounds on $\io \tu$ in Lemma~\ref{lem:bounds}, and consequently, the bounds in \lemitemref{lem:bounds}{lem:bounds:ii} can be made independent of $T^*$. In Lemma~\ref{lem:solutionsremaininS}, then $m_u, m_v, B$ also are independent of $T^*$.
 However, the argument used for (iii) still produces some exponential growth of the constant in \lemitemref{lem:bounds}{lem:bounds:iii} with respect to time, unless $λ\le 0$.
\end{remark}

\subsection{The case of constant \tops{$λ,μ$}{λ,μ} in higher dimensions}\label{sec:constantlamdbamy}
We now first consider the important case of prototypical logistic type source with constants $λ$ and $μ$. With the exception of the decisive term $\io μu^{κ}v$, all integrals on the right of \eqref{energyderivative} can be controlled easily, if $λ$ and $μ$ are constant. We can treat the remaining term by the results of Section~\ref{sec:ioukappav} if $n\ge 3$ and will do so in Lemma~\ref{lem:ODI,ngeq3}.

\begin{lem}\label{lem:upperboundboringtermspositivemu}
 Let $n\in ℕ$,  $λ\in [0,\infty) $, $μ\in(0,∞)$, $κ>1$. Then there is $C>0$ such that for every pair of nonnegative functions $(\tu,\tv)\in C^0(\Ombar)$,
 \[
  -\io λ\tu\tv+\io λ\tu\ln \tu - \io μ\tu^{κ}+\io λu - \io μu^{κ} \ln \tu \le C.
 \]
\end{lem}
\begin{proof}
By elementary computations, $(0,\infty)\ni x\mapsto λ x(1+\ln x) - μ x^{κ}(1+\ln x)$ is bounded from above.
\end{proof}

\begin{lem}\label{lem:ODI,ngeq3}
Let $n\ge3$, \eqref{ass:domain}, $λ \in [0, \infty)$, $μ\in(0,\infty)$, $κ\in (1,\f{n}{n-1})$. Let $γ\in(n-2,n-1)$ and $\gamma < \frac 52 - \kappa$ if $n=3$, $K>0$ and $T^* \in (0, \infty)$.
Then there are $C_1,C_2>0$ and $ε\in(0,1)$
such that every solution $(\tu,\tv)$ of \eqref{prob} in $\Ombar\times[0,T)$ for any $T\in(0,T^*]$ emanating from initial data $(u_0,v_0)$ that satisfy \eqref{eq:init_data}, $\io u_0\le K$ and $\norm[W^{1,\f{n}{γ+1}}(\Om)]{v_0} \le K$
 satisfies
 \begin{equation}\label{eq:diffineq-ngeq3}
  \ddt (-\calF(\tu,\tv))\ge C_1(-\calF(\tu,\tv))_{+}^{\f1{1-ε}} - C_2\qquad \text{in } (0,T).
 \end{equation}
\end{lem}
\begin{proof}
According to Lemma~\ref{lem:solutionsremaininS}, for some $m_u, m_v, B>0$, $(\tu(\cdot,t),\tv(\cdot,t))\in \calS(m_u,m_v,B,γ)$ for all $t\in(0,T)$.

Combining Lemma~\ref{lem;Lyapunov1} with Lemma~\ref{lem:upperboundboringtermspositivemu} and either Lemma~\ref{lem:estioukappav3} or Lemma~\ref{lem:estioukappav4} and an application of Young's inequality, we see that with some $c_1,c_2,c_3>0$ and $ε'\in(0,1)$,
\begin{align*}
\ddt \calF(\tu,\tv)&\le -\calD(\tu,\tv) + c_1 + \io μ\tu^{κ}\tv
\le -\calD(\tu,\tv) + c_1 + c_2\D^{1-ε'}(\tu,\tv) \le -\f12 \calD(\tu,\tv) + c_3
\end{align*}
and hence an application of Lemma~\ref{lem:DgeqF} yields \eqref{eq:diffineq-ngeq3} with $ε$ taken from there.
\end{proof}

\subsection{The case of non-constant \tops{$λ,μ$}{λ,μ}, in \tops{$n\ge3$}{n≥3} and  \tops{$n=2$}{n=2}}\label{sec:nonconstantlambdamy}
Admitting spatial dependence of the source term, as in \eqref{ass:lambdamy}, facilitates estimates also in the two-dimensional setting, and for $n\ge 3$ allows for a wider range of exponents $κ$ (and, in fact, upon the choice of $β=β_{λ}=0$ recovers the results of Section~\ref{sec:constantlamdbamy}).

Regarding the right side of \eqref{energyderivative}, in contrast to the situation in Lemma~\ref{lem:upperboundboringtermspositivemu}, the term $\io λu\ln u$ can, due to the possible degeneracy of $μ$, no longer be directly controlled by $-\io μu^{κ}\ln u$. For $n\ge 3$, we will bound it by, essentially, $\io uv+\calF(u,v)$ (see Lemma~\ref{lem;Lyapunov2}); for the $2$-dimensional setting (and only there), we will rely on the upper bound for $λ$ from \eqref{ass:lambdamy}, cf.\ Lemma~\ref{lem:ddtF+DleC;nonconstantmu}. The main task of Lemma~\ref{lem:ddtF+DleC;nonconstantmu;shortcondition} ($n\ge3$) and Lemma~\ref{lem:ddtF+DleC;nonconstantmu} ($n=2$) will again be the treatment of the integral $\io μu^{κ}v$.

\begin{lem}\label{lem;Lyapunov2}
Let $n\ge 1$, $\Omega\subset\R^n$ be a bounded smooth domain, $λ,μ\in C^0(\Ombar)$ nonnegative, $κ\ge 1$. Then there is $C>0$ such that whenever for some $T\in (0,\infty]$, $(\tu,\tv)\in C^{2,1}(\Ombar\times(0,T))\cap C^0(\Ombar\times[0,T))$ is a solution of \eqref{prob} in $\Ombar\times[0,T)$, we have
\begin{align}\label{energyderivative2}
\ddt\mathcal{F}(\tu(\cdot,t),\tv(\cdot,t)) + \mathcal{D} (\tu(\cdot,t),\tv(\cdot,t))  \le
C + C\calF(\tu(\cdot,t),\tv(\cdot,t)) + C\io u + C\io uv + \io μu^{κ}v,
\end{align}
where $\calF$ and $\calD$ are from \eqref{energy-functional} and \eqref{def:D}, respectively.
\end{lem}
\begin{proof}
 Starting from \eqref{energyderivative}, we estimate $-\io λuv - \io μu^{κ} + \io λu - \io μu^{κ}\ln u\le \norm[\Lom\infty]{λ}\io u + |\Om| \frac{\norm[\Lom\infty]{μ}}{κ\ure}$ and, by nonnegativity of $u\ln u + \f1\ure$ and definition \eqref{energy-functional} of $\calF$,
 $\io λu\ln u=\io λ(u\ln u+\f1\ure)-\f1\ure\io λ\le \norm[\Lom\infty]{λ}\io u\ln u +\f{\norm[\Lom\infty]{λ}|\Omega|}\ure \le \norm[\Lom\infty]{λ} \kl{\calF(u,v)+\io uv + \f{|\Omega|}{\ure}}$.
\end{proof}

\begin{lem}\label{lem:ddtF+DleC;nonconstantmu;shortcondition}
 Let $n\ge 3$, \eqref{ass:domain}, \eqref{ass:lambdamy} and  $κ\in[1, 1+\f{β+n}{n(n-1)})$.
 Then there is $η\in(0,1)$ such that for all $T^*>0$ and $K>0$ there are $C_1,C_2,m_u,m_v,B>0$ with the following property: For all $(u_0,v_0)$ satisfying \eqref{eq:init_data}, $\io u_0\le K$ and \eqref{cond:v-forprofileu},
 for every solution $(\tu,\tv)$ in $\Ombar\times[0,T)$, $T\in(0,T^*]$, of \eqref{prob}, we have
  \begin{align}\label{diffineq-lesssimple}
    \ddt\mathcal{F}(\tu(\cdot,t),\tv(\cdot,t)) + \f12\mathcal{D} (\tu(\cdot,t),\tv(\cdot,t))  \le C_1 + C_2\calF (\tu(\cdot,t),\tv(\cdot,t))
    \qquad \mbox{for all} \ t\in (0,T).
  \end{align}
  Moreover, every such solution satisfies $(\tu(\cdot,t),\tv(\cdot,t))\in \calS(m_u,m_v,B,n-2+η)$ for all $t\in(0,T)$.
\end{lem}
\begin{proof}
  Since $κ<1+\f{β+n}{n(n-1)}=\f{n}{n-1}+\f{β}{n(n-1)}$, we can pick $κ'\in[1,\f{n}{n-1})$ with $κ'\le κ$ such that $κ'=κ$ or $n(n-1)(κ-κ')<β$
  (if $κ<\f n{n-1}$, we take $κ'=κ$; otherwise any $κ'\in[1,\f n{n-1})$ with $κ'>κ-\f{β}{n(n-1)}$ will do).
  We then choose $η\in(0,1)$ so small that $(κ-κ')(n(n-1)+η)\le β$ and, if $n=3$, also $η<\f32-κ'$.
  Note that $η$ depends only on $n$, $κ$ and $β$. Now let $T^*>0$ and $K>0$, and let $(u_0,v_0)$ and $(\tu,\tv)$ be as in the statement.
  By Lemma~\ref{lem:solutionsremaininS}, applied with $γ\defs n-2+η\in(n-2,n-1)$ and with $\max\{K,C\}$ in place of $K$, where $C$ is as in \lemitemref{lem:bounds}{lem:bounds:iii}, there are $m_u,m_v,B>0$ such that $(\tu(\cdot,t),\tv(\cdot,t))\in\calS(m_u,m_v,B,γ)$ for all $t\in(0,T)$, which in particular proves the last claim.

  According to \lemitemref{lem:bounds}{lem:bounds:iii}, there is $c_1>0$ with
  $u(r,t)\le c_1 r^{-n(n-1)-η}$ for all $r\in(0,R)$, $t\in(0,T)$.
  As $γ=1+η<\f52-κ'$ if $n=3$, Lemma~\ref{lem:estioukappav3} ($n=3$) or Lemma~\ref{lem:estioukappav4} ($n\ge 4$), applied with $κ'$ in place of $κ$, provides $ε\in(0,1)$ and $c_2>0$ such that, due to $β-(κ-κ')(n(n-1)+η)\ge 0$ and Young's inequality,
  \begin{align*}
  \io μ\tu^{κ}\tv
  &= \io μ\tu^{κ-κ'} \tu^{κ'}\tv
   \le c_1^{κ-κ'}C_{μ} \io r^{β-(κ-κ')(n(n-1)+η)} \tu^{κ'}\tv\\
  &\le c_1^{κ-κ'}C_{μ} R^{β-(κ-κ')(n(n-1)+η)}\, c_2 (\calD(\tu,\tv)+1)^{1-ε}
   \le \f14\calD(\tu,\tv) + c_3
  \end{align*}
  in $(0,T)$ with some $c_3>0$. Treating $\io \tu\tv$ by Lemma~\ref{lem:shortproof-for-3d} ($n=3$) or Lemma~\ref{lem:estioukappav4} with $κ=1$ ($n\ge4$) in the same way and using $\io\tu\le m_u$, we obtain \eqref{diffineq-lesssimple} from \eqref{energyderivative2}.
\end{proof}

For the two-dimensional case, we cannot rely on Lemma~\ref{lem:estioukappav3}/\ref{lem:estioukappav4}; and, in fact, $\io uv$ alone cannot be controlled by $\calD(u,v)$, cf.~\cite[Proposition~9.1]{mizowin}.
Instead, we employ the pointwise (profile) estimates for solutions, as collected in Lemma~\ref{lem:bounds}.

\begin{lem}\label{lem:ddtF+DleC;nonconstantmu}
 Let $n=2$, \eqref{ass:domain}, \eqref{ass:lambdamy} with $β_{λ}>0$ and $κ\in[1,1+\frac{β}2)$.
 Then there is $η\in(0,1)$ such that for all $T^*>0$ and $K>0$ there are $C,m_u,m_v,B>0$ with the following property: For all $(u_0,v_0)$ as in \eqref{eq:init_data}
 satisfying $\io u_0\le K$, $r^{2+η}u_0(r)\le K$ and $\norm[W^{1,\infty}(\Om)]{|\cdot|^{1+\frac{η}{6}}v_0} \le K$,
for every solution $(\tu,\tv)$ in $\Ombar\times[0,T)$, $T\in(0,T^*]$, of \eqref{prob}, we have
  \begin{align}\label{diffineq-simpler}
    \ddt\mathcal{F}(\tu(\cdot,t),\tv(\cdot,t)) + \mathcal{D} (\tu(\cdot,t),\tv(\cdot,t))  \le C
    \qquad \mbox{for all} \ t\in (0,T).
  \end{align}
  Moreover, every such solution satisfies $(\tu(\cdot,t),\tv(\cdot,t))\in \calS(m_u,m_v,B,η)$ for all $t\in(0,T)$.
\end{lem}
\begin{proof}
 As $κ<1+\frac{β}2$, we can pick $η\in(0,1)$ such that $1+β-(2+η)κ-η>-1$. As $η$ depends only on $κ$ and $β$, we may now let $T^*>0$ and $K>0$, and let $(u_0,v_0)$ and $(\tu,\tv)$ be as in the statement. By Lemma~\ref{lem:solutionsremaininS} (with $γ\defs η$ and with $\max\{K,C\}$ in place of $K$, where $C$ is as in \lemitemref{lem:bounds}{lem:bounds:iii}), there are $m_u,m_v,B>0$ such that $(\tu(\cdot,t),\tv(\cdot,t))\in\calS(m_u,m_v,B,η)$ for all $t\in(0,T)$, and by \lemitemref{lem:bounds}{lem:bounds:iii}, there is $c_1>0$ such that $u(r,t)\le c_1 r^{-2-η}$ for all $r\in(0,R)$, $t\in(0,T)$. Hence
 \[
  \io μ\tu^{κ}\tv \le 2\pi C_{μ} c_1^{κ} B \int_0^R r^{1+β-(2+η)κ-η}\dr \sfed c_2 <\infty
  \qquad \text{in $(0,T)$}.
 \]
 Recalling \eqref{energyderivative}, we ignore the nonpositive terms $-\io λ\tu\tv$ and $-\io μ\tu^{κ}$ and use $\io λ\tu \le \norm[\Lom\infty]{λ} m_u$ and $-μ\tu^{κ}\ln \tu\le \f{\norm[\Lom\infty]{μ}}{κ\ure}$. Finally, with $b\defs\f{β_{λ}}{2+η}$, the pointwise bound for $u$ gives $λ\le C_{λ}r^{β_{λ}}\le C_{λ}c_1^{b}\tu^{-b}$, so that, by the elementary estimate $\xi^{-b}\ln\xi\le\f1{b\ure}$ for $\xi>0$,
 \[
  \io λ\tu\ln\tu
  \le C_{λ}c_1^{b}\io \tu\cdot\tu^{-b}(\ln\tu)_+
  \le \f{C_{λ}c_1^{b}m_u}{b\ure}
  \qquad \text{in $(0,T)$}.
 \]
 Thus, \eqref{diffineq-simpler} holds with $C\defs c_2+\f{\norm[\Lom\infty]{μ}|\Om|}{κ\ure}+\norm[\Lom\infty]{λ}m_u+\f{C_{λ}c_1^{b}m_u}{b\ure}$.
\end{proof}

\begin{remark}
Estimates like those in Lemma~\ref{lem:ddtF+DleC;nonconstantmu} extend to higher dimensions (with a straightforward analogue of the condition being $κ<\frac{2+β}{n(n-1)}$). This case, however, is already covered by Lemma~\ref{lem:ddtF+DleC;nonconstantmu;shortcondition}.
\end{remark}

\begin{lem}\label{lem:diffineq,spatialdep,II}
 Let $n\ge 2$, \eqref{ass:domain}, \eqref{ass:lambdamy} (with $β_{λ}>0$ if $n=2$) and assume $κ\in[1,1+\f{β}2)$ if $n=2$ or $κ\in[1,1+\f{β+n}{n(n-1)})$ if $n\ge 3$, respectively. Then there are $η\in(0,1)$ and $ε\in(0,1)$ such that for all $T^*\in(0,\infty)$ and $K>0$ there are $C_1>0$, $C_2\ge 0$ and $C_3>0$ such that
 for all $(u_0,v_0)$ satisfying \eqref{eq:init_data}, $\io u_0\le K$ and \eqref{cond:v-forprofileu},
for every solution $(\tu,\tv)$ in $\Ombar\times[0,T)$, $T\in(0,T^*]$, of \eqref{prob}, we have
\[
 \ddt (-\calF(\tu,\tv))\ge C_1(-\calF(\tu,\tv))_{+}^{\f1{1-ε}}  +C_2(-\calF(\tu,\tv)) - C_3 \qquad \text{in } (0,T).
\]
\end{lem}
\begin{proof}
According to \eqref{diffineq-lesssimple} of Lemma~\ref{lem:ddtF+DleC;nonconstantmu;shortcondition} (for $n\ge 3$) or the even simpler expression in \eqref{diffineq-simpler} (for $n = 2$), $y\defeq -\calF(\tu,\tv)$ satisfies
\(y'(t)\ge - c_1  + c_2y(t) + \f12\calD(\tu(t),\tv(t)) \) and $(\tu(\cdot,t),\tv(\cdot,t))\in \calS(m_u,m_v,B,γ)$ for suitable $c_1,m_u,m_v,B,γ>0$ and $c_2\ge 0$ (where $η$, and hence $γ$, is taken from these lemmata and does not depend on $T^*$ and $K$)
so that with some $ε\in(0,1)$ (depending only on $n$) and $c_3>0$ from Lemma~\ref{lem:DgeqF} we obtain
\(y'(t)\ge - c_1 + c_2y + c_3 y_+^{\f1{1-ε}}\) on $(0,T)$.
\end{proof}

\subsection{Existence of blow-up solutions}

Both cases of constant and non-constant $λ,μ$ have resulted in differential inequalities of the following common form.

\begin{lem}\label{lem:ODI-short}
 Let $ε\in(0,1)$, $a>0$, $b_1,b_2 \in ℝ$. Then for every $T_1>0$ there is $y_0\in ℝ$ such that for any $T>0$, the existence of a function $y\in C^0([0,T))\cap C^1((0,T))$ satisfying
 \[
  y'(t) \ge a y_{+}^{\f{1}{1-ε}} - b_1 - b_2 y \qquad \text{in } (0,T), \qquad y(0)\ge y_0
 \]
 implies $T<T_1$.
\end{lem}
\begin{proof}
 For sufficiently large initial values, the solution of the superlinear ODE $z'(t) = a z^{\f{1}{1-ε}} (t)-b_1 - b_2 z$ blows up before $t=T_1$.
\end{proof}

Postponing the necessary construction of initial data to Section~\ref{sec:initdata}, we already formulate the final results regarding existence of blow-up solutions of \eqref{prob}.
Of course, this firstly requires the local existence of solutions, as ensured by the following standard result (cf.~\cite[Section~3.1]{BBTW}).

\begin{lem}\label{thm:locex}
Let $n\ge 1$, \eqref{ass:domain}, \eqref{ass:lambdamy}. Then for every $(u_0,v_0)$ as in \eqref{eq:init_data}, the system \eqref{prob} has a unique classical solution $(u,v)$ in the class
\begin{align*}
  u &\in C^{2,1}(\Ombar\times(0,\Tmax)) \cap C^0(\Ombar\times[0,\Tmax)), \\
  v &\in C^{2,1}(\Ombar\times(0,\Tmax)) \cap \bigcap_{q>n} C^0([0,\Tmax);W^{1,q}(\Omega))
\end{align*}
with maximal existence time $\Tmax\in(0,\infty]$ such that, if $\Tmax<\infty$, then $\limsup_{t\nearrow \Tmax}\norm[\Lom\infty]{u(\cdot,t)}=\infty$.
\end{lem}

\begin{thm}\label{lem:BUThm-2d-version-II}
Let $n\ge 2$, \eqref{ass:domain}, \eqref{ass:lambdamy} with $β_{λ}>0$ if $n=2$ and assume $κ\in[1,1+\f{β}2)$ if $n=2$ or $κ\in[1,1+\f{β+n}{n(n-1)})$ if $n\ge 3$.
Let
$u_0\in C^0(\ol{\Omega})$ and $v_0\in W^{1,\infty} (\Omega)$ be radially symmetric and positive in $\ol{\Omega}$. Let $m=\io u_0 >0$ (if $n\ge 3$) or $m>8π+\io u_0$ (if $n=2$).

 Then there are sequences $(u_{0k})_{k\in \mathbb{N}}\subset C^0(\ol{\Omega})$ and $(v_{0k})_{k\in \mathbb{N}}\subset W^{1,\infty}(\Omega)$ of radially symmetric positive functions satisfying $\io u_{0k} = m$ for all  $k\in \mathbb{N}$ and $u_{0k}\to u_0$ in $\Lom p$ and $v_{0k}\to v_0$ in $W^{1,q}(\Om)$ (where $p\in(0,1)$, $q\in[1,2)$ if $n=2$ and $p\in(1,\f{2n}{n+2})$, $q=2$ if $n\ge 3$) such that
  the solution $(u_k,v_k)$ of \eqref{prob} originating from initial data $(u_{0k},v_{0k})$ blows up at $\Tmaxk < 1$.
  At this time, the blow-up set satisfies $\mathcal{B} \defs \{\,x \in \Ombar \mid \exists (x_\ell, t_\ell)_{\ell \in \N} \subset \Ombar \times [0, \Tmaxk) : x_\ell \to x,\, t_\ell \to \Tmaxk,\, u_k(x_\ell, t_\ell) \to \infty\,\} = \{0\}$.
\end{thm}
\begin{proof}
 According to either Lemma~\ref{lem:initdata-2d} ($n=2$) or Lemma~\ref{lem:initdata-higherdim} ($n\ge 3$), there is a sequence
 $(u_{0k},v_{0k})$ converging to $(u_0,v_0)$ in the indicated topologies and such that $\io u_{0k}=m$ for each $k\in ℕ$ and $\calF(u_{0k},v_{0k})\to -\infty$ as $k\to \infty$. We fix $η\in(0,1)$ as in Lemma~\ref{lem:diffineq,spatialdep,II}. Since we may rely on \eqref{statement;ForProfile} or \eqref{statement;HD;ForPrifile} (with $\ep\defs η$ and $\ep\defs\f{η}{3n}$) in the two- and higher-dimensional case, respectively, to see that we have $K\ge m$ such that
 $\io u_{0k}\le K$, $r^{n(n-1)+η}u_{0k}(r)\le K$ and $\norm[W^{1,\infty}(\Om)]{|\cdot|^{n-1+\frac{η}{3n}}v_{0k}} \le K$ for each $k\in ℕ$, by Lemma~\ref{lem:diffineq,spatialdep,II} (with this $K$ and $T^*\defs 1$) there are $c_1>0$, $c_2\ge0$, $c_3>0$ and $ε\in(0,1)$ independent of $k$ such that
for the solution $(u_k,v_k)$ (in $\Ombar\times[0,\Tmaxk)$) of \eqref{prob} with these initial data given by Lemma~\ref{thm:locex}, $y_k(t)\defs -\calF(\tu_k(t),\tv_k(t))$ satisfies $y_k'\ge c_1(y_k)_+^{\f1{1-ε}}+c_2y_k - c_3$ in $(0,\min\{\Tmaxk,1\})$, which on account of $y_k(0)=-\calF(u_{0k},v_{0k})\to \infty$ by Lemma~\ref{lem:ODI-short} (with $T_1=1$) entails $\Tmaxk<1$ for all sufficiently large $k$. The statement concerning $\mathcal{B}$ results from \lemitemref{lem:bounds}{lem:bounds:iii}.
\end{proof}

\begin{corollary}\label{lem:strongerBUthm-higherdim}
 Let $n\ge3$, \eqref{ass:domain}, $λ\in [0, \infty)$, $μ\in(0,\infty)$, $κ\in [1,\f{n}{n-1})$.
 Let $m>0$ and $u_0\in C^0(\ol{\Omega})$ and $v_0\in W^{1,\infty} (\Omega)$ be radially symmetric and positive in $\ol{\Omega}$ with $\io u_0 = m$. Let $p\in (1,\frac{2n}{n+2})$.
 Then there are sequences $(u_{0k})_{k\in \mathbb{N}}\subset C^0(\ol{\Omega})$ and $(v_{0k})_{k\in \mathbb{N}}\subset W^{1,\infty}(\Omega)$ of radially symmetric positive functions satisfying $\io u_{0k} = m$ for all  $k\in \mathbb{N}$ and $u_{0k}\to u_0$ in $\Lom p$ and $v_{0k}\to v_0$ in $W^{1,2}(\Om)$ such that
 the solution $(u_k,v_k)$ of \eqref{prob} originating from initial data $(u_{0k},v_{0k})$ blows up before $T=1$. At this time, the blow-up set satisfies $\mathcal{B}=\{0\}$ (with $\mathcal{B}$ as in Theorem~\ref{lem:BUThm-2d-version-II}).
\end{corollary}
\begin{proof}
 The constants $λ,μ$ satisfy \eqref{ass:lambdamy} with $C_{λ}\defs\max\{λ,1\}$, $C_{μ}\defs μ$ and $β_{λ}=β=0$, and for $β=0$ the condition on $κ$ in Theorem~\ref{lem:BUThm-2d-version-II} reads $κ\in[1,\f{n}{n-1})$. Hence, this is a special case of Theorem~\ref{lem:BUThm-2d-version-II}. We note that for $κ>1$, relying on Lemma~\ref{lem:ODI,ngeq3} (and hence on Lemma~\ref{lem:upperboundboringtermspositivemu}) from Section~\ref{sec:constantlamdbamy} instead of Lemmata~\ref{lem;Lyapunov2}, \ref{lem:ddtF+DleC;nonconstantmu;shortcondition} and \ref{lem:diffineq,spatialdep,II} would have sufficed for the statement of this corollary.
\end{proof}

\section{The classical Keller--Segel system (without logistics)}\label{sec:withoutlogistics}
In this section we collect blow-up results for the classical Keller--Segel system. They were previously known (see \cite{win_bu_higherdim,mizowin}), but with the above, their proofs are shortened and simplified; and it seems appropriate to state these important cases explicitly.

\begin{thm}\label{thm:KSclassical}
 Let $n\ge 2$ and assume \eqref{ass:domain}.
 Let $u_0\in C^0(\ol{\Omega})$ and $v_0\in W^{1,\infty} (\Omega)$ be radially symmetric and positive in $\ol{\Omega}$. Let $m=\io u_0$ (if $n\ge 3$) or $m>8π+\io u_0$ (if $n=2$).
 Then there are sequences $(u_{0k})_{k\in \mathbb{N}}\subset C^0(\ol{\Omega})$ and $(v_{0k})_{k\in \mathbb{N}}\subset W^{1,\infty}(\Omega)$ of radially symmetric positive functions satisfying $\io u_{0k} = m$ for all  $k\in \mathbb{N}$ and $u_{0k}\to u_0$ in $\Lom p$ and $v_{0k}\to v_0$ in $W^{1,q}(\Om)$ (where $p\in(0,1)$, $q\in[1,2)$ if $n=2$ and $p\in(1,\f{2n}{n+2})$, $q=2$ if $n\ge 3$) such that
 the solution $(u_k,v_k)$ of the classical Keller--Segel system (i.e., \eqref{prob} with $λ=μ=0$)
 originating from initial data $(u_{0k},v_{0k})$ blows up before $T=1$.
\end{thm}
\begin{proof}
 The functions $λ\equiv0$ and $μ\equiv0$ satisfy \eqref{ass:lambdamy} (with, e.g., $C_{λ}=C_{μ}=1$ and $β_{λ}=β=1$), and $κ\defs1$ fulfils the conditions of Theorem~\ref{lem:BUThm-2d-version-II} for all $n\ge 2$. Hence, the statement is contained in Theorem~\ref{lem:BUThm-2d-version-II}.
\end{proof}
Building on Section~\ref{sec:DI-and-BU}, this is a short, but not the most natural proof: For $λ=μ=0$, the right-hand side of \eqref{energyderivative} vanishes, so that Sections~\ref{sec:constantlamdbamy} and \ref{sec:nonconstantlambdamy}, which are concerned with a treatment of the source terms, are not needed, and \eqref{energyderivative} reduces to the energy identity \eqref{energyidentity}.

A more direct proof thus reads as follows:
We approximate the initial data by data of sufficiently negative energy (see Lemmata~\ref{lem:initdata-2d} and \ref{lem:initdata-higherdim}; in fact, the estimates in \eqref{statement;ForProfile} and \eqref{statement;HD;ForPrifile} are not needed for this part, and the statements of \cite[Lemma~8.2]{mizowin} and \cite[Lemma~6.1]{win_bu_higherdim} still suffice).
According to Lemma~\ref{lem:solutionsremaininS}, the corresponding solutions remain in some set $\calS(m_u,m_v,B,γ)$, so that the key relation \eqref{eq:DgeqF} of Lemma~\ref{lem:DgeqF} together with \eqref{energyidentity} yields finite-time blow-up by means of an ODI reasoning (cf.\ Lemma~\ref{lem:ODI-short}).

For $n=2$, \eqref{eq:DgeqF} is a consequence of $-\calF(\tu,\tv)\le C(\calD(\tu,\tv)+1)^{\f12}$ (that is, \eqref{esti:FbyD} of Lemma~\ref{lem:newFbyD}); in this case, the proof does not rely on Section~\ref{sec:ioukappav}, and of Section~\ref{sec:pointwise-estimates} only Lemmata~\ref{lm:vr_U_F_V} and \ref{lem:r2u} are used.
Let us note again that compared to \cite{mizowin}, the proof of Lemma~\ref{lem:newFbyD} (i.e., Section~\ref{sec:2d}) is much shortened, as a split of the domain into two instead of three parts suffices (see the discussion in Section~\ref{sec:2d}).

For $n\ge 3$, \eqref{eq:DgeqF} follows from the pointwise upper estimates obtained in Section~\ref{sec:pointwise-estimates}, which rapidly yield $\io uv\le C\D^{1-ε}(\tu,\tv)$; in this case, the proof does not rely on Section~\ref{sec:2d} (which deals with the two-dimensional setting only), and of Section~\ref{sec:ioukappav}, only Lemma~\ref{lem:estioukappav4} (with $κ=1$) is used if $n\ge 4$, while for $n=3$ the much shorter proof of Lemma~\ref{lem:shortproof-for-3d} suffices instead of Lemma~\ref{lem:estioukappav3} (which additionally covers further exponents $κ$ in $\io u^{κ}v$).

\section{Approximating initial data, unbounded energy}\label{sec:initdata}
It remains to show that there are initial data $(\uk, \vk)$ close to given functions $(u_0, v_0)$ satisfying $\mc F(\uk, \vk) \to -\infty$ as $k \to \infty$, where $\mc F$ is as in \eqref{energy-functional}, but being bounded in certain topologies so that Lemma~\ref{lem:bounds} yields uniform bounds for the corresponding solutions of \eqref{prob}.

As it turns out, for this purpose we may take exactly the approximations constructed in \cite[Lemma~8.2]{mizowin} and \cite[Lemma~6.1]{win_bu_higherdim}
for the cases $n = 2$ and $n \ge 3$, respectively.
Compared to these works, we additionally need to check that these $(\uk, \vk)$ comply with the assumptions in \lemitemref{lem:bounds}{lem:bounds:iii} for the singular pointwise estimates of the first solution component.
(Let us note here that this is the reason for formulating a slightly weaker assumption in \lemitemref{lem:bounds}{lem:bounds:iii} than present in \cite{WinklerBlowupProfilesLife2020}:
directly applying the latter would require a uniform $W^{1, \infty}$ bound for $\vk$ which does not hold.)

Up to and including \eqref{statement;conv,-F}, this lemma is nearly verbatim \cite[Lemma~8.2]{mizowin}.
\begin{lem}\label{lem:initdata-2d}
Let $n=2$ and assume \eqref{ass:domain}. Let $u_0\in C^0(\ol{\Omega})$ and $v_0\in W^{1,\infty} (\Omega)$ be radially symmetric and nonnegative.
Then for all $m > 8\pi + \io u_0$
there exist sequences $(\uk)_{k\in \mathbb{N}}$ and $(\vk)_{k\in \mathbb{N}}$ of positive radial functions $\uk \in C^0(\ol{\Omega})$ and $\vk \in W^{1,\infty} (\Omega)$ satisfying
  \(\io \uk = m\) for all $k\in ℕ$
which are such that
\begin{align}\label{statement;conv;Lp;u}
  \uk \to u_0 \quad \mbox{in} \ L^p(\Omega) \quad \mbox{for all} \ p\in (0,1) \quad \mbox{as} \ k\to \infty
\end{align}
as well as
\begin{align}\label{statement;conv;W1p;v}
  \vk \to v_0 \quad \mbox{in} \ W^{1,q}(\Omega) \quad \mbox{for all} \ q\in [1,2) \quad \mbox{as} \ k\to \infty
\end{align}
and such that moreover
\begin{align}\label{statement;conv,-F}
  \calF(\uk,\vk) \to - \infty \quad \mbox{as} \ k\to \infty.
\end{align}
Furthermore, for all $\ep>0$ there is $C_\ep >0$ such that
\begin{align}\label{statement;ForProfile}
  \| |x|^{2+\ep} \uk\|_{L^\infty(\Omega)} \le C_\ep
  \quad \text{and} \quad
  \| |x|^{1+\ep} \vk \|_{W^{1,\infty} (\Omega)} \le C_\ep
  \qquad
  \mbox{for all} \ k\in \mathbb{N}.
\end{align}
\end{lem}

\begin{proof}
 With some $α>1$ such that $m-\io u_0\sfed m_* > 8π\f{α+2}{α+1}$, $B \defs  \frac{(\alpha + 1)m_* }{2(\alpha +2) \pi}$, any sequence $(r_k)_{k\in \N}\subset(0,\min\{1,R\})$ with $\lim_{k\to\infty} r_k=0$, $\ep_k \defs  r_k \ure^{-\frac 1{r_k}}$ so that $ \ln \frac{r_k}{\ep_k} = \frac 1{r_k}$,  $ A_k \defs  \ \frac{(\alpha +1) m_*}{2\pi} r_k^{\alpha +1}$, $a_k \defs  \frac{(\alpha +1) m_*}{ 2\pi } \frac{\ure^{\frac 2{r_k}}}{r_k}$ and $b_k \defs  B \ln \frac{r_k}{\ep_k}=\frac B{r_k}$, we follow \cite[Lemma~8.2]{mizowin} in setting
 \begin{align*}
  \varphi_k(r) \defs 
  \begin{cases}
  a_k & \mbox{if} \ r\in [0,\ep_k],
  \\
  A_k \cdot \frac{\ln^\alpha \frac{r_k}{r}}{r^2} & \mbox{if} \ r\in (\ep_k,r_k],
  \\
  0 & \mbox{if} \ r\in (r_k,R],
  \end{cases} \qquad
  \psi_k(r) \defs 
  \begin{cases}
  b_k & \mbox{if} \ r\in [0,\ep_k],
  \\
  B \ln \frac{r_k}{r} & \mbox{if} \ r\in (\ep_k,r_k],
  \\
  0 & \mbox{if} \ r\in (r_k,R],
  \end{cases}
\end{align*}
and let $\uk=γ_k\hatuk$ for $\hatuk=u_0+\f1k+φ_k$, $γ_k=\frac{m}{\io \hatuk}$ and $\vk=v_0+\f1k+\psi_k$. According to \cite[proof of Lemma~8.2]{mizowin}, this construction ensures $\io \varphi_k \to m_*$ and $\io \psi_k^2 \to 0$ as $k \to \infty$ as well as \eqref{statement;conv;Lp;u}, \eqref{statement;conv;W1p;v} and \eqref{statement;conv,-F}.

Noting from $φ_k$ being monotone decreasing that
\begin{align*}
\io  \varphi_k
= 2\pi \int_0^R \rho \varphi_k(\rho) \drho
\ge 2\pi \int_0^r \rho \varphi_k (\rho)\drho
\ge 2\pi \varphi_k(r) \int_0^r \rho\drho = \pi r^2 \varphi_k(r)
\end{align*}
for all $r\in (0,R)$ and all $k\in \mathbb{N}$,
from the inequality $r^2 (u_0(r) + \frac 1k) \le c_1$ for all $r\in (0,R)$
with some $c_1>0$
and $\gamma_k \to 1$ and $\io \varphi_k \to m_*$ as $k \to \infty$
we show that
\begin{align*}
  r^2 \uk (r) = \gamma_k\cdot r^2 \left( u_0(r) + \frac 1k + \varphi_k(r) \right) \le c_2 \qquad
\mbox{for all} \ r\in (0,R) \ \mbox{and all} \ k\in \mathbb{N}
\end{align*}
with some $c_2>0$.
On the other hand, given $\ep>0$, we fix $c_3>0$ such that $B\ln s\le c_3 s^{\ep}$ for all $s\ge 1$. Noting from
$\psi_k(R) = 0$ and $0 \le -\psi_{kr}(r) \le \frac{B}{r}$ for all $r\in (0,R)$ and $k\in\N$
that for all $r\in (0,R)$ and $k\in\N$,
\begin{align*}
  \psi_k(r) =  - \int_r^R \psi_{kr} (\rho) \drho
  \le \int_r^R \frac B\rho \drho = B \ln \frac Rr \le c_3 \left(\frac Rr\right)^\ep
\end{align*}
and
\begin{align*}
  r^{1+\ep} |\psi_{kr} (r)| \le r^{1+\ep} \cdot \frac Br = B r^\ep,
\end{align*}
we can find $c_4>0$ such that
\begin{align*}
\left| r^{1+\ep} \psi_k(r) \right| = \left| r\cdot r^{\ep} \psi_k(r) \right| \le  c_4 \quad \text{and} \quad
\left| (r^{1+\ep} \psi_k)'(r) \right|\le c_4
\end{align*}
for all $r\in (0,R)$ and $k \in \N$.
This together with $|x|^{1+\ep} (v_0 + \frac 1k) \in W^{1,\infty}(\Omega)$ means that \eqref{statement;ForProfile} holds.
\end{proof}

\begin{lem}\label{lem:initdata-higherdim}
Let $n\ge 3$ and assume \eqref{ass:domain}. Let $m>0$ and $u_0\in C^0(\ol{\Omega})$ and $v_0\in W^{1,\infty} (\Omega)$ be radially symmetric and positive in $\ol{\Omega}$ with $\io u_0 = m$.
Then for each $p\in (1,\frac{2n}{n+2})$ there exist sequences $(\uk)_{k\in \mathbb{N}}\subset C^0(\ol{\Omega})$ and $(\vk)_{k\in \mathbb{N}}\subset W^{1,\infty}(\Omega)$ of radially symmetric positive functions satisfying $\io \uk = m$ for all  $k\in \mathbb{N}$ and
\begin{align}\label{statement;HD;conv,uv}
\uk \to u_0 \quad \mbox{in} \ L^p(\Omega) \quad \mbox{and} \quad \vk \to v_0 \quad \mbox{in} \ W^{1,2}(\Omega) \quad \mbox{as} \ k\to \infty,
\end{align}
but such that with $\calF$ as in \eqref{energy-functional} we have
\begin{align}\label{statement;HD;conv,-F}
  \calF(\uk,\vk ) \to -\infty \quad \mbox{as}\ k\to \infty.
\end{align}
Moreover, for all $\ep > 0$ there exists $C_\ep>0$ such that
\begin{align}\label{statement;HD;ForPrifile}
 \||x|^{n(n-1)+\ep} \uk\|_{L^\infty(\Omega)} \le C_\ep \quad \text{and} \quad
 \||x|^{n-1+\ep} \vk \|_{W^{1,\infty}(\Omega)} \le C_\ep \quad \mbox{for all} \ k\in \mathbb{N}.
\end{align}
\end{lem}
\begin{proof}
In \cite[Lemma~6.1]{win_bu_higherdim}, with some appropriate sequences $(r_k)_{k\in \mathbb{N}} \subset (0,R)$
and $(\eta_k)_{k\in \mathbb{N}} \subset (0,R^2)$ and $\alpha \in (n - \frac np, \frac{n-2}{2})$, it was shown that the functions defined by
$\uk \defs  \frac{m}{\lp{1}{\hatuk}} \hatuk$, where
\begin{align*}
  \hatuk (r) \defs
  \begin{cases}
   u_0(r_k) \left( \frac{r_k^2 + \eta_k}{r^2 + \eta_k} \right)^{\frac{n-\alpha}{2}} & r\in [0,r_k],
   \\
   u_0(r) & r\in (r_k,R],
   \end{cases}
   \quad \text{and} \quad
  \vk (r) \defs
  \begin{cases}
   v_0(r_k) \left( \frac{r_k^2 + \eta_k}{r^2 + \eta_k} \right)^{\frac{\alpha}{2}} & r\in [0,r_k],
   \\
   v_0(r) & r\in (r_k,R],
   \end{cases}
\end{align*}
satisfy \eqref{statement;HD;conv,uv} and \eqref{statement;HD;conv,-F}.
We will show that $(\uk)_{k\in \mathbb{N}}$ and $(\vk)_{k\in\mathbb{N}}$ satisfy \eqref{statement;HD;ForPrifile}.
Let $\ep>0$. Noting that $n(n-1)+\ep -(n-\alpha) > \eps + \alpha > 0$, we obtain
\begin{align*}
 r^{n(n-1)+\ep} \hatuk (r)
 &= u_0(r_k) r^{n(n-1)+\ep} \left( \frac{r_k^2 + \eta_k}{r^2 + \eta_k} \right)^{\frac{n-\alpha}{2}}
\\
 &\le u_0(r_k) \left( {r_k^2 + \eta_k} \right)^{\frac{n-\alpha}{2}}r^{n(n-1)+\ep -(n-\alpha)}
\\
 &\le \lp{\infty}{u_0} \left( {r_k^2 + \eta_k} \right)^{\frac{n-\alpha}{2}}r_k^{n(n-1)+\ep -(n-\alpha)}
\end{align*}
for all $r\in [0,r_k]$, whereas
\begin{align*}
 r^{n(n-1)+\ep} \hatuk (r) = r^{n(n-1)+\ep} u_0(r) \le R^{n(n-1)+\ep} \lp{\infty}{u_0}
\end{align*}
for all $r\in (r_k,R]$.
Since the sequences $(r_k)_{k\in \mathbb{N}}$, $(\eta_k)_{k\in \mathbb{N}}$ are bounded and $m/\lp{1}{\hatuk} \to 1$ as $k\to \infty$,
these estimates imply the first part of \eqref{statement;HD;ForPrifile}.
Moreover, since for all $r\in[0,r_k]$,
\begin{align*}
 r^{n-2+\ep}\cdot  \frac{1}{(r^2+\eta_k)^{\frac \alpha 2}} \le r^{n-2-\alpha +\ep} \le r_k^{n-2-\alpha +\ep} \quad \text{and} \quad
   r^{n-1+\ep } \cdot \frac{r}{(r^2+\eta_k)^{\frac \alpha 2 + 1}} \le r^{n-\alpha -2 +\ep} \le r_k^{n-2-\alpha +\ep},
\end{align*}
we can find $c_1>0$ such that
\begin{align*}
  \left| r^{n-1+\ep} \cdot \vk (r) \right| =  \left| r\cdot r^{n-2+\ep} \cdot \vk (r) \right|  \le c_1
\end{align*}
and
\begin{align*}
  & \mathrel{\hphantom{=}} \left| \frac{\mathrm{d}}{\mathrm{d}r} \left( r^{n-1+\ep} \cdot v_0(r_k) \left( \frac{r_k^2 + \eta_k}{r^2 + \eta_k} \right)^{\frac{\alpha}{2}} \right)(r) \right|
\\
 & \le \left| (n-1+\ep)r^{n-2+\ep}\cdot  v_0(r_k) \left( \frac{r_k^2 + \eta_k}{r^2 + \eta_k} \right)^{\frac{\alpha}{2}}\right| +
  \left| r^{n-1+\ep}\cdot v_0(r_k) \left( r_k^2 + \eta_k \right)^{\frac \alpha 2} \frac{\alpha r }{(r^2+\eta_k)^{\frac \alpha 2 + 1}} \right| \le c_1
\end{align*}
for all $k\in\N$ and $r\in(0,r_k]$, which means the second part of \eqref{statement;HD;ForPrifile}, since the estimate is obvious for $r\in(r_k,R]$ due to $v_0\in W^{1,\infty}(\Om)$.
\end{proof}

\section*{Declaration on the use of generative AI}
The results of this article and their proofs were found by the authors (and already presented in talks since late 2025) before any usage of generative AI for this project.
Claude Opus 5.5 (Anthropic) was then employed as a ``first reviewer'' to check proofs and computations for small errors and inconsistencies and find language mistakes.
The research questions, the results and the proofs, including their formulation and discussion, are due to the authors, with whom full responsibility for this work lies.

\section*{Acknowledgements}
This research was funded by the Deutsche Forschungsgemeinschaft (DFG, German
Research Foundation) -- project no. 552796953 (``Explosions and solvability in cross-diffusive systems of chemotaxis type'', JL) and by the Japan Society for the Promotion of Science
(JSPS KAKENHI Grant Number 25K17265, MM), whose support is gratefully acknowledged.

Moreover, the authors are grateful to M.~Winkler for making \cite{mizowin} accessible to them already as preprint.

\addcontentsline{toc}{section}{References}

\footnotesize
\begin{thebibliography}{10}
\setlength{\itemsep}{0.2pt}

\biblabellink{https://doi.org/10.1142/S021820251550044X}
\bibitem{BBTW}
\textsc{Bellomo, N.}, \textsc{Bellouquid, A.}, \textsc{Tao, Y.}, and
  \textsc{Winkler, M.}:
\newblock {\em Toward a mathematical theory of {{Keller}}--{{Segel}} models of
  pattern formation in biological tissues}.
\newblock Math. Models Methods Appl. Sci., 25(9):1663--1763, 2015.
\newblock

\biblabellink{https://doi.org/10.1090/btran/17}
\bibitem{bellomo_win_fluxlimitbu}
\textsc{Bellomo, N.} and \textsc{Winkler, M.}:
\newblock {\em Finite-time blow-up in a degenerate chemotaxis system with flux
  limitation}.
\newblock Trans. Am. Math. Soc. Ser. B, 4(2):31--67, 2017.
\newblock

\biblabellink{https://doi.org/10.4064/cm-67-2-297-308}
\bibitem{biler_hilhorst_nadzieja}
\textsc{Biler, P.}, \textsc{Hilhorst, D.}, and \textsc{Nadzieja, T.}:
\newblock {\em Existence and nonexistence of solutions for a model of
  gravitational interaction of particles, {{II}}}.
\newblock Colloq. Math., 67(2):297--308, 1994.
\newblock

\biblabellink{https://doi.org/10.4064/cm-66-2-319-334}
\bibitem{biler_nadzieja}
\textsc{Biler, P.} and \textsc{Nadzieja, T.}:
\newblock {\em Existence and nonexistence of solutions for a model of
  gravitational interaction of particles, {{I}}}.
\newblock Colloq. Math., 66(2):319--334, 1994.
\newblock

\biblabellink{https://doi.org/10.1007/s00028-018-0469-8}
\bibitem{biler_zienkiewicz}
\textsc{Biler, P.} and \textsc{Zienkiewicz, J.}:
\newblock {\em Blowing up radial solutions in the minimal {{Keller}}--{{Segel}}
  model of chemotaxis}.
\newblock J. Evol. Equ., 19(1):71--90, 2019.
\newblock

\biblabellink{https://doi.org/10.1007/s00033-021-01524-8}
\bibitem{BFL_relaxed}
\textsc{Black, T.}, \textsc{Fuest, M.}, and \textsc{Lankeit, J.}:
\newblock {\em Relaxed parameter conditions for chemotactic collapse in
  logistic-type parabolic--elliptic {{Keller}}--{{Segel}} systems}.
\newblock Z. Angew. Math. Phys., 72(3):Art.~96, 2021.
\newblock

\biblabellink{https://doi.org/10.1007/s40818-026-00241-7}
\bibitem{BuseghinDavilaDelPinoMusso}
\textsc{Buseghin, F.}, \textsc{D{\'a}vila, J.}, \textsc{del Pino, M.}, and
  \textsc{Musso, M.}:
\newblock {\em Existence of finite time blow-up in {{Keller}}--{{Segel}} system}.
\newblock Ann. PDE, 12(1):Art.~17, 2026.
\newblock

\biblabellink{https://doi.org/10.1007/s00526-025-02944-4}
\bibitem{CaoFuestFinitetimeBlowupFully2025}
\textsc{Cao, X.} and \textsc{Fuest, M.}:
\newblock {\em Finite-time blow-up in fully parabolic quasilinear
  {{Keller}}--{{Segel}} systems with supercritical exponents}.
\newblock Calc. Var. Partial Differ. Equ., 64(3):Art.~89, 2025.
\newblock

\biblabellink{https://doi.org/10.1016/j.anihpc.2009.11.016}
\bibitem{CieslakLaurencotFiniteTimeBlowup2010}
\textsc{Cie\'slak, T.} and \textsc{Lauren\c{c}ot, P.}:
\newblock {\em Finite time blow-up for a one-dimensional quasilinear
  parabolic--parabolic chemotaxis system}.
\newblock Ann. Inst. Henri Poincar\'e C Anal. Non Lin\'eaire, 27(1):437--446,
  2010.
\newblock

\biblabellink{https://doi.org/10.1016/j.jde.2012.01.045}
\bibitem{cieslak_stinner_12}
\textsc{Cie{\'s}lak, T.} and \textsc{Stinner, {\relax Ch}.}:
\newblock {\em Finite-time blowup and global-in-time unbounded solutions to a
  parabolic--parabolic quasilinear {{Keller}}--{{Segel}} system in higher
  dimensions}.
\newblock J. Differ. Equ., 252(10):5832--5851, 2012.
\newblock

\biblabellink{https://doi.org/10.1016/j.jfa.2023.110065}
\bibitem{collot_ghoul_masmoudi_nguyen}
\textsc{Collot, C.}, \textsc{Ghoul, T.-E.}, \textsc{Masmoudi, N.}, and
  \textsc{Nguyen, V.~T.}:
\newblock {\em Collapsing-ring blowup solutions for the {{Keller}}--{{Segel}}
  system in three dimensions and higher}.
\newblock J. Funct. Anal., 285(7):Art.~110065, 2023.
\newblock

\biblabellink{https://doi.org/10.1007/s00205-024-02006-7}
\bibitem{davila_etal}
\textsc{D{\'a}vila, J.}, \textsc{{del Pino}, M.}, \textsc{Dolbeault, J.},
  \textsc{Musso, M.}, and \textsc{Wei, J.}:
\newblock {\em Existence and stability of infinite time blow-up in the
  {{Keller}}--{{Segel}} system}.
\newblock Arch. Ration. Mech. Anal., 248(4):Art.~61, 2024.
\newblock

\biblabellink{https://doi.org/10.1016/j.nonrwa.2019.103022}
\bibitem{fuest_logistic_bu}
\textsc{Fuest, M.}:
\newblock {\em Finite-time blow-up in a two-dimensional {{Keller}}--{{Segel}}
  system with an environmental dependent logistic source}.
\newblock Nonlinear Anal. Real World Appl., 52:Art.~103022, 2020.
\newblock

\biblabellink{https://doi.org/10.1007/s00030-021-00677-9}
\bibitem{fuest_approaching}
\textsc{Fuest, M.}:
\newblock {\em Approaching optimality in blow-up results for
  {{Keller}}--{{Segel}} systems with logistic-type dampening}.
\newblock Nonlinear Differ. Equ. Appl. NoDEA, 28(2):Art.~16, 2021.
\newblock

\biblabellink{https://doi.org/10.3934/dcds.2024148}
\bibitem{FuestEtAlLocationBlowupPoints2025}
\textsc{Fuest, M.}, \textsc{Lankeit, J.}, and \textsc{Mizukami, M.}:
\newblock {\em Location of blow-up points in fully parabolic chemotaxis systems
  with spatially heterogeneous logistic source}.
\newblock Discrete Contin. Dyn. Syst., 45(6):1809--1822, 2025.
\newblock

\biblabellink{https://doi.org/10.1002/mma.9324}
\bibitem{fuest_lankeit_tanaka}
\textsc{Fuest, M.}, \textsc{Lankeit, J.}, and \textsc{Tanaka, Y.}:
\newblock {\em Critical mass phenomena in higher dimensional quasilinear
  {{Keller}}--{{Segel}} systems with indirect signal production}.
\newblock Math. Methods Appl. Sci., 46(13):14362--14378, 2023.
\newblock

\biblabellink{https://doi.org/10.1002/mana.19981950106}
\bibitem{GajewskiZachariasGlobalBehaviourReactiondiffusion1998}
\textsc{Gajewski, H.} and \textsc{Zacharias, K.}:
\newblock {\em Global behaviour of a reaction--diffusion system modelling
  chemotaxis}.
\newblock Math. Nachr., 195:77--114, 1998.
\newblock

\biblabellink{http://eudml.org/doc/84273}
\bibitem{HV}
\textsc{Herrero, M.~A.} and \textsc{Vel{\'a}zquez, J. J.~L.}:
\newblock {\em A blow-up mechanism for a chemotaxis model}.
\newblock Ann. Sc. Norm. Super. Pisa Cl. Sci. (4), 24(4):633--683, 1997.

\biblabellink{https://doi.org/10.1017/S0956792501004363}
\bibitem{horstmann_wang}
\textsc{Horstmann, D.} and \textsc{Wang, G.}:
\newblock {\em Blow-up in a chemotaxis model without symmetry assumptions}.
\newblock Eur. J. Appl. Math., 12(2):159--177, 2001.
\newblock

\biblabellink{https://doi.org/10.2307/2153966}
\bibitem{JL}
\textsc{J{\"a}ger, W.} and \textsc{Luckhaus, S.}:
\newblock {\em On explosions of solutions to a system of partial differential
  equations modelling chemotaxis}.
\newblock Trans. Am. Math. Soc., 329(2):819--824, 1992.
\newblock

\biblabellink{https://doi.org/10.1016/j.jmaa.2021.125409}
\bibitem{lan_attr_rep}
\textsc{Lankeit, J.}:
\newblock {\em Finite-time blow-up in the three-dimensional fully parabolic
  attraction-dominated attraction--repulsion chemotaxis system}.
\newblock J. Math. Anal. Appl., 504(2):Art.~125409, 2021.
\newblock

\biblabellink{https://doi.org/10.1365/s13291-019-00210-z}
\bibitem{lanwin_survey_facing}
\textsc{Lankeit, J.} and \textsc{Winkler, M.}:
\newblock {\em Facing low regularity in chemotaxis systems}.
\newblock Jahresber. Dtsch. Math.-Ver., 122:35--64, 2019.
\newblock

\biblabellink{https://doi.org/10.1016/j.jmaa.2018.04.015}
\bibitem{lin_mu_zhong}
\textsc{Lin, K.}, \textsc{Mu, C.}, and \textsc{Zhong, H.}:
\newblock {\em A blow-up result for a quasilinear chemotaxis system with
  logistic source in higher dimensions}.
\newblock J. Math. Anal. Appl., 464(1):435--455, 2018.
\newblock

\biblabellink{https://arxiv.org/abs/2612.01090}
\bibitem{LinZhangFinitetimeBlowupCriterion2026}
\textsc{Lin, K.} and \textsc{Zhang, W.}
\newblock {\em Finite-time blow-up criterion for the fully parabolic
  {{Keller}}--{{Segel}} system in higher dimension}, 2026.
\newblock Preprint, arXiv:2612.01090.

\biblabellink{https://arxiv.org/abs/2504.12231}
\bibitem{LiuWangZhouFiniteTimeBlowup2025}
\textsc{Liu, J.}, \textsc{Wang, Y.}, and \textsc{Zhou, T.}
\newblock {\em Finite time blowup for {{Keller}}--{{Segel}} equation with
  logistic damping in three dimensions}, 2025.
\newblock Preprint, arXiv:2504.12231.

\biblabellink{https://doi.org/10.1137/19M1280570}
\bibitem{MizoguchiCriterionInitialEnergy2020}
\textsc{Mizoguchi, N.}:
\newblock {\em Criterion on initial energy for finite-time blowup in
  parabolic--parabolic {{Keller}}--{{Segel}} system}.
\newblock SIAM J. Math. Anal., 52(6):5840--5864, 2020.
\newblock

\biblabellink{https://doi.org/10.1016/j.matpur.2019.10.004}
\bibitem{mizo_JMPA}
\textsc{Mizoguchi, N.}:
\newblock {\em Finite-time blowup in {{Cauchy}} problem of parabolic--parabolic
  chemotaxis system}.
\newblock J. Math. Pures Appl. (9), 136:203--238, 2020.
\newblock

\biblabellink{}
\bibitem{mizowin}
\textsc{Mizoguchi, N.} and \textsc{Winkler, M.}:
\newblock {\em Blow-up in the two-dimensional parabolic {{Keller}}--{{Segel}}
  system}.
\newblock Preprint.

\biblabellink{https://eudml.org/doc/121927}
\bibitem{nagai2001}
\textsc{Nagai, T.}:
\newblock {\em Blowup of nonradial solutions to parabolic--elliptic systems
  modeling chemotaxis in two-dimensional domains}.
\newblock J. Inequal. Appl., 6(1):37--55, 2001.

\biblabellink{http://www.math.kobe-u.ac.jp/HOME/fe/xml/mr1610709.xml}
\bibitem{NSY}
\textsc{Nagai, T.}, \textsc{Senba, T.}, and \textsc{Yoshida, K.}:
\newblock {\em Application of the {{Trudinger}}--{{Moser}} inequality to a
  parabolic system of chemotaxis}.
\newblock Funkc. Ekvacioj, 40(3):411--433, 1997.

\biblabellink{https://doi.org/10.1016/S0362-546X(01)00815-X}
\bibitem{OTYM}
\textsc{Osaki, K.}, \textsc{Tsujikawa, T.}, \textsc{Yagi, A.}, and
  \textsc{Mimura, M.}:
\newblock {\em Exponential attractor for a chemotaxis--growth system of
  equations}.
\newblock Nonlinear Anal., 51(1):119--144, 2002.
\newblock

\biblabellink{https://doi.org/10.1016/j.jtbi.2018.06.019}
\bibitem{painter_selforganisation}
\textsc{Painter, K.~J.}:
\newblock {\em Mathematical models for chemotaxis and their applications in
  self-organisation phenomena}.
\newblock J. Theor. Biol., 481:162--182, 2019.
\newblock

\biblabellink{https://doi.org/10.1007/s00208-013-1002-6}
\bibitem{raphael_schweyer}
\textsc{Rapha{\"e}l, P.} and \textsc{Schweyer, R.}:
\newblock {\em On the stability of critical chemotactic aggregation}.
\newblock Math. Ann., 359(1--2):267--377, 2014.
\newblock

\biblabellink{https://doi.org/10.1002/mma.6475}
\bibitem{tanaka_yokota}
\textsc{Tanaka, Y.} and \textsc{Yokota, T.}:
\newblock {\em Blow-up in a parabolic--elliptic {{Keller}}--{{Segel}} system
  with density-dependent sublinear sensitivity and logistic source}.
\newblock Math. Methods Appl. Sci., 43(12):7372--7396, 2020.
\newblock

\biblabellink{https://doi.org/10.1142/S0218202512500443}
\bibitem{tao_wang}
\textsc{Tao, Y.} and \textsc{Wang, Z.-A.}:
\newblock {\em Competing effects of attraction vs. repulsion in chemotaxis}.
\newblock Math. Models Methods Appl. Sci., 23(1):1--36, 2013.
\newblock

\biblabellink{https://doi.org/10.4171/JEMS/749}
\bibitem{taowin_indirectbu}
\textsc{Tao, Y.} and \textsc{Winkler, M.}:
\newblock {\em Critical mass for infinite-time aggregation in a chemotaxis
  model with indirect signal production}.
\newblock J. Eur. Math. Soc., 19(12):3641--3678, 2017.
\newblock

\biblabellink{https://doi.org/10.1016/j.jmaa.2011.05.057}
\bibitem{win_logisticbuhigherdim}
\textsc{Winkler, M.}:
\newblock {\em Blow-up in a higher-dimensional chemotaxis system despite
  logistic growth restriction}.
\newblock J. Math. Anal. Appl., 384(2):261--272, 2011.
\newblock

\biblabellink{https://doi.org/10.1016/j.matpur.2013.01.020}
\bibitem{win_bu_higherdim}
\textsc{Winkler, M.}:
\newblock {\em Finite-time blow-up in the higher-dimensional
  parabolic--parabolic {{Keller}}--{{Segel}} system}.
\newblock J. Math. Pures Appl. (9), 100(5):748--767, 2013.
\newblock

\biblabellink{https://doi.org/10.1007/s00033-018-0935-8}
\bibitem{win_ZAMP}
\textsc{Winkler, M.}:
\newblock {\em Finite-time blow-up in low-dimensional {{Keller}}--{{Segel}}
  systems with logistic-type superlinear degradation}.
\newblock Z. Angew. Math. Phys., 69(2):Art.~40, 2018.
\newblock

\biblabellink{https://doi.org/10.1007/s11854-020-0109-4}
\bibitem{WinklerBlowupProfilesLife2020}
\textsc{Winkler, M.}:
\newblock {\em Blow-up profiles and life beyond blow-up in the fully parabolic
  {{Keller}}--{{Segel}} system}.
\newblock J. Anal. Math., 141(2):585--624, 2020.
\newblock

\end{thebibliography}

\makeatletter
\providecommand*{\href}[2]{#2}
\@ifundefined{biblabellink@orig}{\let\biblabellink@orig\@biblabel}{}
\gdef\biblabellink@url{}
\providecommand*{\biblabellink}[1]{\gdef\biblabellink@url{#1}}
\def\@biblabel#1{\ifx\biblabellink@url\@empty\biblabellink@orig{#1}\else\href{\biblabellink@url}{\biblabellink@orig{#1}}\fi}
\makeatother

\end{document}